\documentclass[letterpaper,11pt,reqno,onefignum,onetabnum]{amsart}
\usepackage[english]{babel}
\usepackage{amsmath}
\usepackage{amsthm}
\usepackage[toc,page,title,titletoc]{appendix}
\usepackage[foot]{amsaddr}
\usepackage[dvipsnames]{xcolor}
\usepackage{hyperref}
\hypersetup{
	colorlinks = true,
	linkcolor = OliveGreen,
	anchorcolor = OliveGreen,
	citecolor = OliveGreen,
	filecolor = OliveGreen,
	urlcolor = OliveGreen
}
\usepackage{float}
\usepackage{placeins}
\usepackage{lipsum}
\usepackage{amsfonts}
\usepackage{amssymb}
\usepackage{graphicx}
\usepackage{epstopdf}
\usepackage{cases}
\usepackage{multirow}
\ifpdf
\DeclareGraphicsExtensions{.eps,.pdf,.png,.jpg}
\else
\DeclareGraphicsExtensions{.eps}
\fi

\usepackage{tikz}
\usepackage{booktabs}%
\usepackage{hhline}
\usetikzlibrary{matrix}
\usetikzlibrary{arrows}
\usepackage{verbatim}
\usepackage{mathrsfs}
\usepackage{bm}
\usepackage{color}
\usepackage{xcolor}
\usepackage{caption}
\usepackage{subcaption}
\usepackage{enumitem}

\newcommand{\N}{\mathbb{N}}
\newcommand{\R}{\mathbb{R}}

\newcommand{\inner}[2]{\langle #1,#2\rangle}

\newcommand{\Ha}{\mathcal{H}}

\DeclareMathOperator{\dom}{dom}
\DeclareMathOperator{\gph}{gph}

\DeclareMathOperator{\dist}{dist}
\DeclareMathOperator*{\argmin}{argmin}
\DeclareMathOperator{\prox}{prox}

\newcommand{\zer}{\operatorname{zer}}
\newtheorem{theorem}{Theorem}[section]
\newtheorem{lemma}[theorem]{Lemma}

\newtheorem{proposition}[theorem]{Proposition}
\newtheorem{remark}[theorem]{Remark}
\newtheorem{definition}[theorem]{Definition}

\usepackage{geometry}
\numberwithin{equation}{section}

\numberwithin{equation}{section}

\DeclareMathAlphabet{\mathpzc}{OT1}{pzc}{m}{it}

\title[Convergence Rates of Inertial Dynamics under Metric 
Subregularity]{\vspace*{-2cm} Convergence Rates of Inertial Dynamics under Metric 
Subregularity}
\author{Raul T. Marcavillaca$^1$}
\address{$^1$Departamento de Ingeniería Matemática, Universidad de Concepción, Concepción, Chile {\it 
		E-mail address:} 
	{\sf{raultm.rt@gmail.com;
rtintaya@udec.cl}}.}
\author{Fernando Rold\'an$^2$}
\address{$^2$Departamento de Ingeniería Matemática and CI$^2$MA, Universidad de Concepción, Concepción, Chile. {\it 
		E-mail address:} 
	{\sf{fernandoroldan@udec.cl}}. }

\begin{document}
	\begin{abstract}
We study a family of dynamical systems in a real Hilbert space governed by the Yosida approximation of a maximally monotone operator. First, we study a first-order dynamics and we derive rates of convergence of the trajectories under metric subregularity. Next, we study a second-order dynamical system with time-varying positive damping. The damping coefficient is a power of time which goes from constant to vanishing damping. The regularization parameter grows as the inverse square of the damping coefficient. Under an explicit condition on the parameters, every trajectory converges weakly to a zero of the operator. If, in addition, the operator is metrically subregular, the trajectory converges strongly, and we obtain convergence rates for the distance of the trajectory to a solution, the velocity, the acceleration, and the Yosida residual. When the subregularity orders are greater than or equal to one, the rates are exponential under constant damping, stretched exponential when the damping vanishes more slowly than the inverse of time, and polynomial when it is inversely proportional to time; for smaller orders, the rates are polynomial. Moreover, if the operator is the subdifferential of a proper, convex, and lower semicontinuous function with local growth of order greater than two, we obtain faster polynomial rates for the trajectory and for the objective gap at the proximal point. Numerical experiments illustrate the influence of the damping exponent.  	
		\par
		\bigskip
		
		\noindent \textbf{Keywords.} {\it Maximally monotone operators, Yosida regularization, inertial dynamics, metric subregularity, strong convergence, convergence rates.}
		\par
		\bigskip \noindent
		2020 {\it Mathematics Subject Classification.} {47H05, 37N40, 65K05, 
			65K15, 90C25.}
	\end{abstract}	
	\maketitle

\section{Introduction}
Let $\Ha$ be a real Hilbert space and let $T:\Ha\rightrightarrows\Ha$ be a
maximally monotone operator. We consider the problem of finding
$x\in\Ha$ such that
\begin{equation}\label{eq:zero-problem}
0\in T(x),
\end{equation}
under the assumption that its solution set $S$ is nonempty. This
problem covers, among others, convex minimization, convex--concave
saddle point problems and monotone variational inequalities
\cite{BC17,Roc70,RW98}. For instance, if $T=\partial f$ is the
subdifferential of a proper, convex and lower semicontinuous function
$f$, then $T$ is maximally monotone \cite{Roc70b} and $S$ is the set of
minimizers of $f$. The proximal point algorithm \cite{Roc76} is the basic
iterative method for solving \eqref{eq:zero-problem}. Its convergence
rates under metric subregularity and related error bounds were studied
in \cite{LM12,Roc23,wang2023}, the effect of relaxation on the linear
rate of generalized proximal methods was analyzed in \cite{CY14,TY18},
and local rates for submonotone operators were obtained in \cite{RT25}.

A complementary approach consists of studying continuous-time dynamical
systems whose trajectories converge to points of $S$, and from which
algorithms can be derived by time discretization \cite{AA-2001,AAS-16,AL20}.
The simplest one is the evolution inclusion $\dot x(t)\in-T(x(t))$. When
$T=\partial f$, its trajectories converge weakly to minimizers of $f$
\cite{Bru75}, but for a general maximally monotone operator they may fail
to converge; for instance, for a rotation in the plane they remain on a
circle (see \cite[Table~1]{AP19}). Replacing $T$ by its Yosida
approximation $T_\mu$, $\mu>0$ (see Section~\ref{sec:preliminaries}),
leads to the first-order Yosida flow
\begin{equation}\label{eq:intro-first}
\dot x(t)+T_\mu x(t)=0 .
\end{equation}
The operator $T_\mu$ is single-valued and $\mu$-cocoercive, even when $T$
has a skew component, and its zeros coincide with those of $T$.
Consequently, the trajectories of \eqref{eq:intro-first} converge weakly
to points of $S$. Moreover, the explicit Euler discretization of
\eqref{eq:intro-first} with step $\mu$ is the proximal point algorithm
$x_{k+1}=J_{\mu T}x_k$. Dynamical systems governed by resolvents, with a
parameter depending on time, were used in \cite{AA-2001,AAS-16} to derive a
proximal-Newton method.

For convex potentials, second-order gradient dynamics with constant
damping were studied in \cite{A00}, and time-dependent viscosity was
considered in \cite{AC17}. Time rescaling relates heavy-ball and
Nesterov-type dynamics and leads to fast proximal methods
\cite{ABHN26,ACR19}. For second-order equations with a nonpotential
term, weak convergence of the trajectories was established in
\cite{AM11} by exploiting the cocoercivity of that term. As in the
first-order case, this motivates replacing $T$ by $T_\lambda$, now with
a parameter $\lambda$ depending on time.

In this paper, we first consider the first-order Yosida flow
\eqref{eq:intro-first}, for which we establish strong convergence and
rates under metric subregularity. Next,
we study the family of inertial dynamics
\begin{equation}\label{eq:intro-dyn}
\ddot x(t)+\frac{\alpha}{t^r}\dot x(t)+T_{ct^{2r}}x(t)=0,
\qquad t\ge t_0>0,
\end{equation}
where $\alpha>1$, $c>0$ and $r\in[0,1]$. The damping coefficient ranges
from constant damping, for $r=0$, to the vanishing damping $\alpha/t$,
for $r=1$, and the product of the regularization parameter and the
square of the damping coefficient is constant. For $r=1$, system
\eqref{eq:intro-dyn} was studied in \cite{AP19}, where weak convergence
of the trajectories to a point of $S$ was proved. Moreover, under a
quadratic growth condition on the graph of $T$, assumed on the whole
space, it was shown in \cite{AP19} that $\dist(x(t),S)\to0$ and that
$x(t)$ converges strongly when $S$ is a singleton, without a convergence
rate for the trajectory. General pairs of damping and regularization
functions, including the power laws in \eqref{eq:intro-dyn}, were
analyzed in \cite{AC18}, where weak convergence and, in the
subdifferential case, estimates for the objective values were obtained.

Metric $q$-subregularity of $T$ at a point $\bar x\in S$ bounds the
distance to $S$ by a power of $\dist(0,T(x))$ for $x$ near $\bar x$
\cite{LM12,MO15}. For subdifferentials of convex functions, this
property is equivalent to a local growth condition on the objective
function \cite{AG08,ZN15}, and it is related to slope characterizations
of error bounds \cite{AzeCorvellec04} and to {\L}ojasiewicz inequalities
\cite{BDLM10}. In discrete time, these connections yield complexity
estimates for first-order descent methods \cite{BNPS17} and linear
convergence of proximal methods under quadratic growth \cite{DL18}. In
continuous time, convergence rates for inertial gradient dynamics with a
smooth potential satisfying geometric assumptions were obtained in
\cite{SDR20}. To the best of our knowledge, convergence rates in norm for
the trajectories of \eqref{eq:intro-dyn} under metric subregularity are
not available, even for $r=1$.

The main difficulty is that weak convergence alone does not ensure that
the trajectory enters the ball where the error bound holds. To overcome
it, we apply the subregularity of $T$ at the resolvent images of points
on the segments joining the weak limit $x_\infty$ with the trajectory,
and we use an energy anchored at each zero of $T$. The contributions of
this paper are the following.
\begin{itemize}
\item For the first-order Yosida flow \eqref{eq:intro-first}, metric
$q$-subregularity at the weak limit yields strong convergence, with a
polynomial rate for $0<q<1$ and an exponential rate for $q\ge1$.
\item For \eqref{eq:intro-dyn}, we provide a Lyapunov analysis valid for
every $r\in[0,1]$ under an explicit condition on the parameters, and we
prove that every trajectory converges weakly to some $x_\infty\in S$.
For $r=1$, this condition is weaker than the one used in
\cite{AP19,AC18}.
\item If $T$ is metrically $q$-subregular at $x_\infty$, the trajectory of
\eqref{eq:intro-dyn} converges strongly, and we obtain rates for the
distance to $x_\infty$, the velocity, the acceleration and the Yosida
residual. For $q\ge1$, these rates are exponential for $r=0$, stretched
exponential for $0<r<1$, and polynomial for $r=1$; for $0<q<1$, they are
polynomial. In particular, under the growth condition of
\cite{AP19}, we obtain for $r=1$ a polynomial rate of convergence.
\item When $T=\partial f$, we recover the estimates of \cite{AC18} for
the objective values. Moreover, under local growth of the objective at
$x_\infty$ and for $0\le r<1$, we obtain faster polynomial rates for the
trajectory and for the objective gap at the proximal point than those
given by subregularity alone.
\item We illustrate the results with a planar rotation, which is
metrically subregular but does not satisfy the growth condition of
\cite{AP19}, and with power functions. For the rotation, intermediate
values of $r$ yield smaller distances to the solution at large times
than $r=0$ and $r=1$.
\end{itemize}

The paper is organized as follows. Section~\ref{sec:preliminaries}
collects the preliminaries. In Section~\ref{sec:first-order}, we study
the first-order Yosida flow. Section~\ref{sec:power-damping} contains
the energy estimates, the weak and strong convergence results and the
convergence rates for \eqref{eq:intro-dyn}, together with the rotation
example. In Section~\ref{sec:subdifferential}, we consider the
subdifferential case and the power functions. Finally,
Section~\ref{sec:conclusions} contains some conclusions and final remarks.

\section{Preliminaries, basic results and general notation}\label{sec:preliminaries}

We denote by $\Ha$ a real Hilbert space with inner product $\inner{\cdot}{\cdot}$ and induced norm $\|\cdot\|$, and endow $\Ha\times\Ha$ with the canonical product Hilbert structure. Strong convergence and weakly convergence are denoted by $\to$ and  $\rightharpoonup$, respectively.
Let $J \colon \Ha \to \Ha$ be a single valued operator. Given $L>0$, we said that $J$ is $L$-Lispchitz continuous if
\begin{equation*}
    \|Jx-Jy\|\leq \frac{1}L\|x-y\|, \qquad \forall (x,y) \in \Ha^2
\end{equation*}
and $J$ is nonexpansive if it $1$-Lispchitz continuous.
The operator $J$ is $L^{-1}$-cocoercive if
\begin{equation*}
    \langle x-y,Jx-Jy\rangle\geq L\|Jx-Jy\|^2\qquad \forall (x,y) \in \Ha^2.
\end{equation*}
Note that, if $J$ is $L^{-1}$-cocoercive then it is  $L$-Lispchitz continuous.
Let $T:\Ha\rightrightarrows\Ha$ be a set valued operator. We denote by $\gph T$ the graph of $T$ and it is defined by $\gph T=\{(u,v)\in \Ha^2: v\in Tu\}$. The operator $T$ is \emph{monotone} if $\langle z-z',v-v'\rangle\ge0$ for all $(z,v),(z',v')\in\gph T$. It is $\eta$-\emph{strongly monotone}, for some $\eta>0$, if
\begin{equation*}
\langle x-y,u-v\rangle\ge \eta\|x-y\|^2,\qquad \forall (x,u),(y,v)\in\gph T.
\end{equation*}
A monotone operator is \emph{maximally monotone} if its graph is maximal, with respect to set inclusion, among monotone subsets of $\Ha\times\Ha$. We write $\zer T:=T^{-1}(0)$.

For $\lambda>0$, the resolvent and the Yosida approximation of a maximally monotone operator $T$ are, respectively,
\begin{equation*}
J_{\lambda T}:=(I+\lambda T)^{-1},\qquad T_\lambda:=\frac1\lambda(I-J_{\lambda T}).
\end{equation*}
From \cite[Corollary~23.11 \& Proposition~23.38]{BC17} we have the following lemma.
\begin{lemma}\label{lem:yosida}
Let $\lambda>0$, let $T:\Ha\rightrightarrows\Ha$ be a maximally monotone operator. Then,
\begin{enumerate}
    \item\label{lem:yosida1} For every $x\in\Ha$, $\lambda^{-1}(x-J_{\lambda T}x)=T_\lambda x\in T(J_{\lambda T}
x)$.
\item
$\zer T_\lambda=\zer T$
\item\label{lem:yosida3} 
$J_{\lambda T}$ is nonexpansive.
\item
$T_\lambda$ is $\lambda$-cocoercive, thus, it is
$\lambda^{-1}$-Lipschitz continuous.
\item\label{lem:yosida5} 
For every $x\in\Ha$,
$\|x-J_{\lambda T} x\|=\lambda\|T_\lambda x\|\le\dist(x,S)$.
\end{enumerate}
\end{lemma}
The normal cone to a nonempty closed convex set $X$ is denoted by $N_X$, while $P_X$ denotes the metric projection onto $X$. For a nonempty set $S\subset\Ha$,
\begin{equation*}
\dist(x,S):=\inf_{z\in S}\|x-z\|.
\end{equation*}
For a proper, convex and lower semicontinuous function
$f:\Ha\to\mathbb R\cup\{+\infty\}$, we write $\partial f$ for its
convex subdifferential. Its proximal map and Moreau envelope are
defined, for $\lambda>0$, by
\begin{equation}\label{eq:prox-moreau-def}
\prox_{\lambda f}(x)
:=\argmin_{u\in\Ha}
\left\{f(u)+\frac{\|x-u\|^2}{2\lambda}\right\},
\quad
f_\lambda(x):=\inf_{u\in\Ha}
\left\{f(u)+\frac{\|x-u\|^2}{2\lambda}\right\}.
\end{equation}
The minimizer is unique, and
$J_{\lambda\partial f}=\prox_{\lambda f}$,
$(\partial f)_\lambda=\nabla f_\lambda$, and
\begin{equation}\label{eq:moreau-identity} 
f_\lambda(x)=f(\prox_{\lambda f}x)
+\frac{\|x-\prox_{\lambda f}x\|^2}{2\lambda}.
\end{equation}
For further properties of Moreau envelope, see   \cite{ATC} and \cite[Chapter~12]{BC17}.

We now recall the notion of metric $q-$subregularity. 
\begin{definition}
Let $T:\Ha\rightrightarrows\Ha$, $S:=\zer T\ne\varnothing$, and $q>0$.
 $T$ is metrically $q$-subregular at $\bar x\in S$ for $0$
if there exist $\kappa,\rho>0$ such that
\begin{equation}\label{eq:msr}
\dist(x,S)\le\kappa\,\dist(0,T(x))^q,
\qquad x\in B(\bar x,\rho).
\end{equation}
We set $\dist(0,T(x))=+\infty$ when $T(x)=\varnothing$.
\end{definition}
For Hölder orders $0<q\le1$ and general orders $q>0$, see
\cite{LM12,MO15}, respectively. If $T$ is $\eta$-strongly monotone and $\zer T\neq\varnothing$, then $\zer T$ is a singleton and $T$ is metrically subregular with $q=1$ and modulus $1/\eta$; indeed, the corresponding error bound holds globally.

\begin{remark}\label{rmk:AP-growth}
The growth condition used in \cite[Eq.~(82)]{AP19} requires the existence of $\nu>0$ such that
\begin{equation}\label{eq:AP-growth}
\langle u,x-z\rangle\ge \nu\,\dist(x,S)^2,\qquad u\in T(x),\quad z\in S.
\end{equation}
For a maximally monotone operator, $S=\zer T$ is closed and convex. Taking $z=P_Sx$ in \eqref{eq:AP-growth} and using Cauchy--Schwarz gives
\begin{equation*}
\dist(x,S)\le \nu^{-1}\|u\|,
\end{equation*}
whenever $x\notin S$; hence \eqref{eq:AP-growth} implies metric subregularity with $q=1$. The converse is false in general. For instance, the skew rotation $T(x_1,x_2)=(-x_2,x_1)$ is metrically subregular with modulus one, while $\langle T x,x\rangle=0$ for every $x$, so \eqref{eq:AP-growth} cannot hold with $\nu>0$.
\end{remark}
In the next section we make use of the following generalization of
Gronwall’s inequality; see \cite[Lemma 4]{CET21}.
\begin{lemma}[Bihari--LaSalle inequality]\label{lm:BL}
Let $u:[0,+\infty[\,\to[0,+\infty[$ be locally absolutely continuous, and
let $k>0$ and $\vartheta\in\,]0,1[$ be such that
$\dot u(t)\le-k\,u(t)^{1/\vartheta}$ for almost every $t\ge0$. Then
\[
u(t)\le\Bigl(\frac{\vartheta}{(1-\vartheta)k\,t}\Bigr)^{\vartheta/(1-\vartheta)},
\qquad t>0.
\]
\end{lemma}
Now, we recall the continuous form of Opial's lemma \cite{Op67}. 
\begin{lemma}[Opial]\label{lm:Opial}
Let $S$ be a nonempty subset of $\Ha$, and let $x:[t_0,+\infty[\,\to\Ha$.
Assume that
\begin{enumerate}
\item[(i)] for every $z\in S$, $\lim_{t\to+\infty}\|x(t)-z\|$ exists;
\item[(ii)] every weak sequential limit point of $x(t)$, as $t\to+\infty$,
belongs to $S$.
\end{enumerate}
Then $x(t)$ converges weakly, as $t\to+\infty$, to a point in $S$.
\end{lemma}
To close this section, we introduce the following elementary inequality for quadratic forms on
$\Ha\times\Ha$, which will be used in Sections~\ref{sec:power-damping}
and~\ref{sec:subdifferential}.
\begin{lemma}\label{lem:quadform}
Let $a_1,a_2,a_{12}\in\mathbb R$ and set
$$
\lambda_\pm(a_1,a_{12},a_2):=\frac{a_1+a_2\pm\sqrt{(a_1-a_2)^2+4a_{12}^2}}{2}.
$$
Then, for all $x,y\in\Ha$, with $\lambda_\pm:=\lambda_\pm(a_1,a_{12},a_2)$,
\begin{equation}\label{eq:quadform}
\lambda_-\bigl(\|x\|^2+\|y\|^2\bigr)
\le a_1\|x\|^2+2a_{12}\langle x,y\rangle+a_2\|y\|^2
\le\lambda_+\bigl(\|x\|^2+\|y\|^2\bigr).
\end{equation}
Moreover, $\lambda_->0$ if and only if $a_1, a_2>0$ and $a_{12}^2<a_1a_2$.
If $\Ha\neq\{0\}$, both constants in \eqref{eq:quadform} are sharp.
\end{lemma}

\section{First-order Yosida dynamics}\label{sec:first-order}
Throughout this section, $T:\Ha\rightrightarrows\Ha$ is maximally monotone,
$S:=\zer T$ is nonempty and $\mu>0$. Since $T_\mu$ is globally Lipschitz,
the Cauchy problem
\begin{equation}\label{eq:Yflow}
\dot x(t)+T_\mu x(t)=0,\qquad x(0)=x_0,
\end{equation}
has a unique global $C^1$ solution. We first show that every trajectory
converges weakly to a zero of $T$, and then that metric subregularity at
this limit yields strong convergence and convergence rates.

\begin{proposition}\label{prop:first-order-weak}
Let $x(\cdot)$ be the solution of \eqref{eq:Yflow}. Then the following
hold.
\begin{enumerate}
\item\label{prop:first-order-weak1} For every $z\in S$ and $t\ge0$,
\begin{equation}\label{eq:fejer-first}
\frac{d}{dt}\frac12\|x(t)-z\|^2\le-\mu\|T_\mu x(t)\|^2
\end{equation}
and
\begin{equation}\label{eq:C2}
\frac{d}{dt}\frac12\dist(x(t),S)^2\le-\mu\|T_\mu x(t)\|^2 .
\end{equation}
In particular, $x(\cdot)$ is Fej\'er monotone with respect to $S$, the
function $t\mapsto\dist(x(t),S)$ is nonincreasing, and
$\int_0^{+\infty}\|T_\mu x(t)\|^2\,dt\le\dist(x_0,S)^2/(2\mu)$.
\item\label{prop:first-order-weak2} The function
$t\mapsto\|T_\mu x(t)\|$ is nonincreasing, and
\begin{equation}\label{eq:residual-first}
\|T_\mu x(t)\|\le\frac{\dist(x_0,S)}{\sqrt{2\mu t}},\qquad t>0.
\end{equation}
\item\label{prop:first-order-weak3} There exists $x_\infty\in S$ such that
$x(t)\rightharpoonup x_\infty$ weakly as $t\to+\infty$, and
\begin{equation}\label{eq:dist-limit-first}
\|x(t)-x_\infty\|\le2\dist(x(t),S),\qquad t\ge0 .
\end{equation}
\end{enumerate}
\end{proposition}
\begin{proof}
\ref{prop:first-order-weak1} Fix $z\in S$. By Lemma~\ref{lem:yosida},
$T_\mu$ is $\mu$-cocoercive and $T_\mu z=0$. Hence, \eqref{eq:Yflow}
gives
$$
\frac{d}{dt}\frac12\|x(t)-z\|^2
=\langle x(t)-z,\dot x(t)\rangle
=-\langle x(t)-z,T_\mu x(t)-T_\mu z\rangle
\le-\mu\|T_\mu x(t)\|^2,
$$
which is \eqref{eq:fejer-first}. Since $T$ is maximally monotone, $S$ is
closed and convex \cite[Proposition~23.39]{BC17}. Hence the function
$\frac12\dist(\cdot,S)^2$ is Fr\'echet differentiable, with gradient
$I-P_S$ \cite[Proposition~18.23]{BC17}. The chain rule and the same
computation with $P_Sx(t)$ in place of $z$ give \eqref{eq:C2}. Now,
\eqref{eq:fejer-first} shows that $t\mapsto\|x(t)-z\|$ is nonincreasing
for every $z\in S$, and \eqref{eq:C2} shows that
$t\mapsto\dist(x(t),S)$ is nonincreasing. Finally, integrating
\eqref{eq:C2} over $[0,t]$, we obtain
$$
\mu\int_0^t\|T_\mu x(\tau)\|^2\,d\tau
\le\frac12\dist(x_0,S)^2-\frac12\dist(x(t),S)^2
\le\frac12\dist(x_0,S)^2 .
$$

\ref{prop:first-order-weak2} Fix $h>0$. Since $t\mapsto x(t+h)$ also
solves the differential equation in \eqref{eq:Yflow}, the monotonicity of
$T_\mu$ yields
$$
\frac{d}{dt}\frac12\|x(t+h)-x(t)\|^2
=-\langle T_\mu x(t+h)-T_\mu x(t),x(t+h)-x(t)\rangle\le0 .
$$
Hence, for $0\le t\le t'$, we have
$\|x(t'+h)-x(t')\|\le\|x(t+h)-x(t)\|$. Dividing by $h$ and letting
$h\downarrow0$, we obtain $\|\dot x(t')\|\le\|\dot x(t)\|$, that is,
$\|T_\mu x(t')\|\le\|T_\mu x(t)\|$. Consequently, by
part~\ref{prop:first-order-weak1},
$$
t\|T_\mu x(t)\|^2\le\int_0^t\|T_\mu x(\tau)\|^2\,d\tau
\le\frac{\dist(x_0,S)^2}{2\mu},\qquad t>0,
$$
which is \eqref{eq:residual-first}.

\ref{prop:first-order-weak3} We verify the two hypotheses of
Lemma~\ref{lm:Opial}. The first one follows from the Fej\'er monotonicity
established in part~\ref{prop:first-order-weak1}. For the second one,
let $t_n\to+\infty$ be such that $x(t_n)\rightharpoonup\bar x$. By
Lemma~\ref{lem:yosida}.\ref{lem:yosida1}, for every $n \in \N$,
$$
x(t_n)-J_{\mu T}x(t_n)=\mu T_\mu x(t_n)
\qquad\text{and}\qquad
T_\mu x(t_n)\in T\bigl(J_{\mu T}x(t_n)\bigr).
$$
By \eqref{eq:residual-first}, $T_\mu x(t_n)\to0$, and therefore
$J_{\mu T}x(t_n)\rightharpoonup\bar x$. Since the graph of $T$ is
sequentially closed in the weak--strong topology
\cite[Proposition~20.38(ii)]{BC17}, we conclude that $(\bar x,0)\in\gph T$,
that is, $\bar x\in S$. Hence, Lemma~\ref{lm:Opial} yields
$x(t)\rightharpoonup x_\infty$ for some $x_\infty\in S$.

Finally, fix $t\ge0$. For every $s\ge t$, Fej\'er monotonicity with
$z=P_Sx(t)$ gives
$$
\|x(s)-P_Sx(t)\|\le\|x(t)-P_Sx(t)\|=\dist(x(t),S).
$$
Letting $s\to+\infty$ and using the weak lower semicontinuity of the norm,
we obtain $\|x_\infty-P_Sx(t)\|\le\dist(x(t),S)$. The triangle
inequality now gives \eqref{eq:dist-limit-first}.
\end{proof}

The weak limit identifies the zero at which we impose subregularity. We
apply this local assumption to resolvent points of segments joining
$x_\infty$ to the trajectory, which remain in a prescribed ball.

\begin{proposition}\label{prop:first-order-strong}
Let $x(\cdot)$ be the solution of \eqref{eq:Yflow}, and let $x_\infty\in S$
be its weak limit given by
Proposition~\ref{prop:first-order-weak}.\ref{prop:first-order-weak3}. If
$T$ is metrically $q$-subregular at $x_\infty$ for some $q>0$, then
$x(t)\to x_\infty$ strongly as $t\to+\infty$.
\end{proposition}
\begin{proof}
Let $\kappa,\rho>0$ be the constants in \eqref{eq:msr} with
$\bar x=x_\infty$. By
Proposition~\ref{prop:first-order-weak}.\ref{prop:first-order-weak1},
the limit
$$
\ell:=\lim_{t\to+\infty}\|x(t)-x_\infty\|
$$
exists and $\|x(t)-x_\infty\|\le\|x_0-x_\infty\|$ for every $t\ge0$. We
must prove that $\ell=0$. Fix $\tau\in\,]0,1[$ such that
$\tau\|x_0-x_\infty\|<\rho$ and, for $t\ge0$, set
$$
z_t:=x_\infty+\tau\bigl(x(t)-x_\infty\bigr),
$$
which satisfies $\|z_t-x_\infty\|\le\tau\|x_0-x_\infty\|<\rho$. Since
$z_t-x(t)=-(1-\tau)(x(t)-x_\infty)$ and $z_t-x_\infty=\tau(x(t)-x_\infty)$,
the $\mu$-cocoercivity of $T_\mu$ and $T_\mu x_\infty=0$, applied to the
pairs $(z_t,x(t))$ and $(z_t,x_\infty)$, give
\begin{align*}
\mu\|T_\mu z_t-T_\mu x(t)\|^2
&\le-(1-\tau)\langle T_\mu z_t-T_\mu x(t),x(t)-x_\infty\rangle,\\
\mu\|T_\mu z_t\|^2
&\le\tau\langle T_\mu z_t,x(t)-x_\infty\rangle .
\end{align*}
Multiplying the first inequality by $\tau$ and the second one by
$1-\tau$, and adding them, the terms involving
$\langle T_\mu z_t,x(t)-x_\infty\rangle$ cancel, and we obtain
\begin{equation}\label{eq:radial-first}
\begin{aligned}
\mu\bigl[\tau\|T_\mu z_t-T_\mu x(t)\|^2+(1-\tau)\|T_\mu z_t\|^2\bigr]
&\le\tau(1-\tau)\langle T_\mu x(t),x(t)-x_\infty\rangle\\
&\le\tau(1-\tau)\|x_0-x_\infty\|\,\|T_\mu x(t)\| .
\end{aligned}
\end{equation}
By \eqref{eq:residual-first}, the right-hand side of
\eqref{eq:radial-first} tends to $0$, and hence $T_\mu z_t\to0$. Moreover,
since the resolvent is nonexpansive and fixes $x_\infty$,
$\|J_{\mu T}z_t-x_\infty\|\le\|z_t-x_\infty\|<\rho$, and by
Lemma~\ref{lem:yosida}.\ref{lem:yosida1},
$$
z_t-J_{\mu T}z_t=\mu T_\mu z_t
\qquad\text{and}\qquad
T_\mu z_t\in T\bigl(J_{\mu T}z_t\bigr).
$$
Therefore, \eqref{eq:msr} at $J_{\mu T}z_t$ and the triangle inequality
give
\begin{equation}\label{eq:radial-gap-first}
\dist(z_t,S)
\le\|z_t-J_{\mu T}z_t\|+\dist(J_{\mu T}z_t,S)
\le\mu\|T_\mu z_t\|+\kappa\|T_\mu z_t\|^q\longrightarrow0 .
\end{equation}

Now fix $t\ge0$. For every $u\ge t$, Fej\'er monotonicity with
$z=P_Sz_t\in S$ gives $\|x(u)-P_Sz_t\|\le\|x(t)-P_Sz_t\|$. Since
$x(u)\rightharpoonup x_\infty$,
$$
\|x(u)-P_Sz_t\|^2
=\|x(u)-x_\infty\|^2+2\langle x(u)-x_\infty,x_\infty-P_Sz_t\rangle
+\|x_\infty-P_Sz_t\|^2
\longrightarrow\ell^2+\|x_\infty-P_Sz_t\|^2
$$
as $u\to+\infty$. Hence,
\begin{equation}\label{eq:radial-limit-first}
\ell^2+\|x_\infty-P_Sz_t\|^2\le\|x(t)-P_Sz_t\|^2,\qquad t\ge0 .
\end{equation}
Since $\|z_t-P_Sz_t\|=\dist(z_t,S)\to0$ by \eqref{eq:radial-gap-first},
$\|x_\infty-z_t\|=\tau\|x(t)-x_\infty\|\to\tau\ell$ and
$\|x(t)-z_t\|=(1-\tau)\|x(t)-x_\infty\|\to(1-\tau)\ell$, we have
$$
\|x_\infty-P_Sz_t\|\to\tau\ell
\qquad\text{and}\qquad
\|x(t)-P_Sz_t\|\to(1-\tau)\ell
$$
as $t\to+\infty$. Letting $t\to+\infty$ in \eqref{eq:radial-limit-first},
we obtain $(1+\tau^2)\ell^2\le(1-\tau)^2\ell^2$, which is equivalent to
$-2\tau\ell^2\ge0$. Since $\tau>0$, we conclude that $\ell=0$.
\end{proof}

Strong convergence ensures that, after some time, the trajectory remains
in the ball where the local error bound holds. This gives the following
rates.

\begin{theorem}\label{cor:yosida-regimes}
Let $x(\cdot)$ be the solution of \eqref{eq:Yflow}, let $x_\infty\in S$ be
its weak limit, and suppose that $T$ is metrically $q$-subregular at
$x_\infty$ for some $q>0$, with constants $\kappa,\rho>0$ as in
\eqref{eq:msr}. By Proposition~\ref{prop:first-order-strong}, there exists
$t_1\ge0$ such that $\|x(t_1)-x_\infty\|<\rho$. Fix such a $t_1$. Then,
for every $t\ge t_1$,
\begin{equation}\label{eq:C1}
\dist(x(t),S)\le\mu\|T_\mu x(t)\|+\kappa\|T_\mu x(t)\|^q
\qquad\text{and}\qquad
\|T_\mu x(t)\|\le\frac{\dist(x(t),S)}{\mu}\le\frac{\rho}{\mu}.
\end{equation}
Moreover, the following assertions hold.
\begin{enumerate}
\item\label{cor:yosida-regimes1} If $0<q<1$, then, with
$K_q:=\mu(\rho/\mu)^{1-q}+\kappa$,
$$
\|x(t)-x_\infty\|
\le2\left(\frac{q\,K_q^{2/q}}{2\mu(1-q)(t-t_1)}\right)^{\frac{q}{2(1-q)}},
\qquad t>t_1 .
$$
In particular,
$\|x(t)-x_\infty\|=\mathcal O\bigl(t^{-\frac{q}{2(1-q)}}\bigr)$.
\item\label{cor:yosida-regimes2} If $q\ge1$, then, with
$\omega:=\mu\bigl(\mu+\kappa(\rho/\mu)^{q-1}\bigr)^{-2}$,
$$
\|x(t)-x_\infty\|\le2\dist(x(t_1),S)\,e^{-\omega(t-t_1)},
\qquad t\ge t_1 .
$$
\end{enumerate}
In both cases, $\|\dot x(t)\|=\|T_\mu x(t)\|\le\dist(x(t),S)/\mu$
satisfies the same estimates, up to the factor $1/(2\mu)$.
\end{theorem}
\begin{proof}
Let $t\ge t_1$. By Fej\'er monotonicity with $z=x_\infty$,
$\|x(t)-x_\infty\|\le\|x(t_1)-x_\infty\|<\rho$. Since the resolvent is
nonexpansive and fixes $x_\infty$, we also have
$\|J_{\mu T}x(t)-x_\infty\|<\rho$. Moreover, by Lemma~\ref{lem:yosida}.\ref{lem:yosida1},
$T_\mu x(t)\in T(J_{\mu T}x(t))$ and
$x(t)-J_{\mu T}x(t)=\mu T_\mu x(t)$. Therefore, \eqref{eq:msr} at
$J_{\mu T}x(t)$ and the triangle inequality give
$$
\dist(x(t),S)\le\|x(t)-J_{\mu T}x(t)\|+\dist(J_{\mu T}x(t),S)
\le\mu\|T_\mu x(t)\|+\kappa\|T_\mu x(t)\|^q .
$$
The second inequality in \eqref{eq:C1} follows from Lemma~\ref{lem:yosida}.\ref{lem:yosida5}
and $\dist(x(t),S)\le\|x(t)-x_\infty\|<\rho$.

\ref{cor:yosida-regimes1} Suppose that $0<q<1$. By \eqref{eq:C1}, for
$t\ge t_1$,
$$
\dist(x(t),S)\le\bigl(\mu\|T_\mu x(t)\|^{1-q}+\kappa\bigr)\|T_\mu x(t)\|^q
\le K_q\|T_\mu x(t)\|^q,
$$
and \eqref{eq:C2} gives
$$
\frac{d}{dt}\dist(x(t),S)^2\le-2\mu\|T_\mu x(t)\|^2
\le-2\mu K_q^{-2/q}\dist(x(t),S)^{2/q}.
$$
Lemma~\ref{lm:BL}, applied to $s\mapsto\dist(x(t_1+s),S)^2$ with
$k:=2\mu K_q^{-2/q}$ and $\vartheta:=q$, yields
$$
\dist(x(t),S)
\le\left(\frac{q\,K_q^{2/q}}{2\mu(1-q)(t-t_1)}\right)^{\frac{q}{2(1-q)}},
\qquad t>t_1 .
$$
The claim follows from \eqref{eq:dist-limit-first}.

\ref{cor:yosida-regimes2} Suppose that $q\ge1$. By \eqref{eq:C1},
$\|T_\mu x(t)\|^q\le(\rho/\mu)^{q-1}\|T_\mu x(t)\|$ for $t\ge t_1$, and
hence
$$
\dist(x(t),S)\le\Bigl(\mu+\kappa\Bigl(\frac{\rho}{\mu}\Bigr)^{q-1}\Bigr)
\|T_\mu x(t)\| .
$$
Combining this inequality with \eqref{eq:C2}, we obtain
$$
\frac{d}{dt}\dist(x(t),S)^2\le-2\omega\dist(x(t),S)^2,\qquad t\ge t_1,
$$
and Gronwall's lemma gives
$\dist(x(t),S)\le\dist(x(t_1),S)e^{-\omega(t-t_1)}$ for $t\ge t_1$. The
claim follows from \eqref{eq:dist-limit-first}.
\end{proof}

\begin{remark}
\begin{enumerate}
\item The explicit Euler scheme for \eqref{eq:Yflow} with step $\mu$ is
the proximal point algorithm $x_{k+1}=J_{\mu T}x_k$, and
Theorem~\ref{cor:yosida-regimes} is the continuous counterpart of the
rates for that algorithm under metric subregularity \cite[Theorem 7.3]{LM12} for $q\in[0,1[$ and \cite[Theorem 3.6]{wang2023} for $q\geq1$.
\item No smallness condition on $x_0$ is required: the subregularity
assumption is used only at the limit $x_\infty$ selected by the
trajectory, after the time $t_1$. If $\|x_0-x_\infty\|<\rho$, one can
take $t_1=0$. If $T$ is metrically $q$-subregular at every point of $S$,
with constants depending on the point, the conclusions of
Theorem~\ref{cor:yosida-regimes} hold for every $x_0\in\Ha$.
\end{enumerate}
\end{remark}

\section{Inertial Yosida dynamics with power-law damping}
\label{sec:power-damping}

Throughout this section $T:\Ha\rightrightarrows\Ha$ is maximally monotone
and $S:=\zer T$ is nonempty.  We study the one-parameter family
\begin{align}\label{eq:power_HB}
\left\{
       \begin{array}{ll}
 \ddot x(t)+\frac{\alpha}{t^r}\dot x(t)+T_{ct^{2r}}x(t)=0,
\qquad t\ge t_0>0, \\[2mm]
			x(t_0)=x_0,~ \dot{x}(t_0)=v_0.
        \end{array}
        \right.
\end{align}
where $\alpha>1$, $c>0$, and $r\in[0,1]$. The two endpoints recover the
previously studied regimes. Indeed, for $r=0$, \eqref{eq:power_HB} reduces to
the fixed-damping Yosida dynamic
$$
\ddot x(t)+\alpha\dot x(t)+T_cx(t)=0,
$$
whereas, for $r=1$,
$$
\ddot x(t)+\frac{\alpha}{t}\dot x(t)+T_{ct^2}x(t)=0.
$$
In particular, the choice $c=(1+\varepsilon)/\alpha^2$ in the latter case
corresponds to the regularization considered in \cite{AP19}.
Time-dependent damping and Yosida regularization, including the pair
$(\alpha t^{-r},ct^{2r})$, were studied in \cite{AC18}; geometric rates
for unregularized gradient dynamics are given in \cite{SDR20}.
Here we seek rates for the trajectory and the residual under local metric
subregularity.

We set
\begin{equation}\label{eq:lambda_t}
\lambda_t:=ct^{2r}\ \ge\ ct_0^{2r}>0,\qquad t\ge t_0 .
\end{equation}
The damping suggests working with the weighted velocity $t^r\dot x(t)$.
The factor $t^{-r}$ then appears in the energy dissipation estimate.
We write its primitive as
\begin{equation}\label{eq:Phi_r}
\Phi_r(t):=\int_{t_0}^t\tau^{-r}\,d\tau
=
\begin{cases}
\displaystyle \frac{t^{1-r}-t_0^{1-r}}{1-r}, & 0\le r<1,\\[2mm]
\displaystyle \log(t/t_0), & r=1.
\end{cases}
\end{equation}
In particular, for every $r\in[0,1]$, $\Phi_r(t)\to+\infty$ when $t\to +\infty$.
After factoring out $t^{-r}$ in the equation for the weighted velocity,
the remaining damping coefficient and its bounds are
\begin{equation}\label{eq:Gamma_r}
\Gamma_r(t):=\alpha-r t^{r-1},\qquad
\gamma_-:=\inf_{t\ge t_0}\Gamma_r(t)=\alpha-r t_0^{r-1},
\qquad
\gamma_+:=\sup_{t\ge t_0}\Gamma_r(t).
\end{equation}
Here $\gamma_+=\alpha$ for $0\le r<1$ and $\gamma_+=\alpha-1$ for $r=1$.
At the endpoints $r=\{0,1\}$, $\Gamma_r$ is constant. We assume throughout that
\begin{equation}\label{eq:power_parameter}
\gamma_->0,\qquad c\gamma_-^2>1.
\end{equation}
The second inequality is equivalent to the existence of $a\in(0,\gamma_-)$
such that $ac(\gamma_--a)>1/4$: the maximum over that interval is
$c\gamma_-^2/4$, attained at $a=\gamma_-/2$. For $r<1$ and
$c\alpha^2>1$, one may increase the starting time $t_0$ to ensure
\eqref{eq:power_parameter}, since $\alpha-rt^{r-1}\to\alpha$. At $r=1$ it reduces to
$c(\alpha-1)^2>1$.

\subsection{Energy estimates}
Since $T_{\lambda_t}$ is $\lambda_t^{-1}$-Lipschitz continuous, with
$\lambda_t\ge ct_0^{2r}$ by \eqref{eq:lambda_t}, and depends continuously
on $t$, the Cauchy--Lipschitz theorem ensures that, for every
$(x_0,v_0)\in\Ha\times\Ha$, \eqref{eq:power_HB} has a unique global
solution $x\in C^2([t_0,+\infty[;\Ha)$; see also \cite{AC18,AP19}. We
first write the equation for the weighted velocity $t^r\dot x(t)$.
\begin{lemma}\label{lem:timechange}
Let $x(\cdot)$ solve \eqref{eq:power_HB}. For $t\ge t_0$, set
\begin{equation}\label{eq:defv_B_t}
v(t):=t^r\dot x(t),\qquad
B_t:=t^{2r}T_{\lambda_t}=\frac1c(I-J_{\lambda_t T}).
\end{equation}
Then
\begin{equation}\label{eq:power_log_system}
\dot x(t)=t^{-r}v(t),\qquad
\dot v(t)=-t^{-r}\bigl(\Gamma_r(t)v(t)+B_tx(t)\bigr),
\end{equation}
where $\gamma_-\le\Gamma_r(t)\le\gamma_+$ and
\begin{equation}\label{eq:Gamma_prime_power}
\dot\Gamma_r(t)=r(1-r)t^{r-2}\ge0,\qquad
\int_{t_0}^t\dot\Gamma_r(u)\,du=\Gamma_r(t)-\Gamma_r(t_0).
\end{equation}
\end{lemma}
\begin{proof}
Differentiating $v=t^r\dot x$ and substituting \eqref{eq:power_HB} gives
\begin{equation*}
\begin{aligned}
\dot v(t)
&=rt^{r-1}\dot x(t)+t^r\ddot x(t)\\
&=-(\alpha-rt^{r-1})\dot x(t)-t^rT_{\lambda_t}x(t)\\
&=-t^{-r}\bigl(\Gamma_r(t)v(t)+B_tx(t)\bigr).
\end{aligned}
\end{equation*}
This yields \eqref{eq:power_log_system}. Differentiating
\eqref{eq:Gamma_r} gives \eqref{eq:Gamma_prime_power}.
\end{proof}

The same scaling of the Yosida term gives a cocoercivity constant that
is independent of $t$. We shall also need the corresponding resolvent identities.

\begin{lemma}\label{lem:rescaled}
For every $t\ge t_0$, $B_t$ is $c$-cocoercive and $\zer B_t=S$.
For $u\in\Ha$ and $y=J_{\lambda_t T}u$, one has
$$
u-y=cB_tu,\qquad t^{-2r}B_tu\in T(y),\qquad c\|B_tu\|\le\dist(u,S).
$$
\end{lemma}
\begin{proof}
Since $T_{\lambda_t}$ is $\lambda_t$-cocoercive, for $u,w\in\Ha$ we have
\[
\begin{aligned}
\langle B_tu-B_tw,u-w\rangle
&=t^{2r}\langle T_{\lambda_t}u-T_{\lambda_t}w,u-w\rangle\\
&\ge t^{2r}\lambda_t\|T_{\lambda_t}u-T_{\lambda_t}w\|^2
=c\|B_tu-B_tw\|^2.
\end{aligned}
\]
The remaining assertions follow from $B_t=t^{2r}T_{\lambda_t}$,
$\lambda_t=ct^{2r}$ and Lemma~\ref{lem:yosida}.
\end{proof}

We use an energy anchored at each zero to control the trajectory
relative to that point. Taking the infimum over all zeros yields a
second energy that controls the distance to $S$.

\begin{proposition}\label{prop:power-energy}
Let $T:\mathcal H\rightrightarrows\mathcal H$ be maximally monotone with
$S:=T^{-1}(0)\neq\varnothing$. Let $r\in[0,1]$, $t_0>0$, $\alpha>1$,
$c>0$, let $\Gamma_{r}$, $\gamma_{-}$, $\gamma_{+}$ be defined in
\eqref{eq:Gamma_r}, and let $a \in\, ]0,\gamma_{-}[$ be such that
\begin{equation}\label{eq:a_power}
ac(\gamma_--a)>\frac14.
\end{equation}
Define
\begin{equation}\label{eq:ma_Ma_power}
m_a:=\frac{1+a\gamma_--\sqrt{(1-a\gamma_-)^2+4a^2}}4,\qquad
M_a:=\frac{1+a\gamma_++\sqrt{(1-a\gamma_+)^2+4a^2}}4,
\end{equation}
\begin{equation}\label{eq:delta_power}
\delta_a:=
\frac{\gamma_--a+ac-\sqrt{(\gamma_--a-ac)^2+1}}2>0,
\end{equation}
and
$$
\chi_r(t):=
\exp\!\left[
-\frac{a}{2m_a}
\bigl(\Gamma_r(t)-\Gamma_r(t_0)\bigr)
\right],
\qquad
\chi_*:=
\exp\!\left[
-\frac{a}{2m_a}(\gamma_+-\gamma_-)
\right].
$$
Let $x(\cdot)$ be the solution of \eqref{eq:power_HB}, and use $v,B_t$
from Lemma~\ref{lem:timechange}. For $z\in S$ and $t\ge t_0$, define
\begin{equation}\label{eq:energy_anchored}
\begin{aligned}
\mathcal E_r^z(t)
&:=\frac{t^{2r}}2\|\dot x(t)\|^2
 +at^r\langle\dot x(t),x(t)-z\rangle
 +\frac{a\Gamma_r(t)}2\|x(t)-z\|^2,\\
\mathcal F_r^z(t)&:=\chi_r(t)\mathcal E_r^z(t),
\end{aligned}
\end{equation}
and let
\begin{equation}\label{eq:def_energia_d_b}
\begin{aligned}
\mathcal E_r(t)&:=\inf_{z\in S}\mathcal E_r^z(t),&
\mathcal F_r(t)&:=\chi_r(t)\mathcal E_r(t)
=\inf_{z\in S}\mathcal F_r^z(t),\\
d(t)&:=\dist(x(t),S),&
b(t)&:=\|B_tx(t)\|.
\end{aligned}
\end{equation}
Then $\chi_r$ is nonincreasing, $\chi_*\le\chi_r\le1$, and the following
assertions hold.
\begin{enumerate}
\item\label{prop:power-energy1} For every $z\in S$ and $t\ge t_0$,
\begin{equation}\label{eq:anchored-energy-bounds}
m_a\bigl(t^{2r}\|\dot x(t)\|^2+\|x(t)-z\|^2\bigr)
\le\mathcal E_r^z(t)
\le M_a\bigl(t^{2r}\|\dot x(t)\|^2+\|x(t)-z\|^2\bigr),
\end{equation}
\begin{equation}\label{eq:Eprime_anchored}
\begin{aligned}
\dot{\mathcal E}_r^z(t)
={}&-t^{-r}\Bigl[(\Gamma_r(t)-a)\|v(t)\|^2
 +\langle v(t),B_tx(t)\rangle
 +a\langle x(t)-z,B_tx(t)\rangle\Bigr]+\frac a2\dot\Gamma_r(t)\|x(t)-z\|^2,
\end{aligned}
\end{equation}
and
\begin{equation}\label{eq:anchored-energy-diss}
\dot{\mathcal F}_r^z(t)
\le-\delta_a\chi_r(t)t^{-r}\bigl(\|v(t)\|^2+b(t)^2\bigr).
\end{equation}
\item\label{prop:power-energy2} The reduced energy $\mathcal F_r$ is
continuously differentiable, and, for every $t\ge t_0$,
\begin{equation}\label{eq:power_energy_equiv}
m_a\bigl(t^{2r}\|\dot x(t)\|^2+d(t)^2\bigr)
\le\mathcal E_r(t)
\le M_a\bigl(t^{2r}\|\dot x(t)\|^2+d(t)^2\bigr),
\end{equation}
\begin{equation}\label{eq:power_energy_diss}
\dot{\mathcal F}_r(t)
\le-\delta_a\chi_r(t)t^{-r}\bigl(\|v(t)\|^2+b(t)^2\bigr).
\end{equation}
\item\label{prop:power-energy3} For each $z\in S$, $\mathcal F_r^z$ is nonincreasing,
as is $\mathcal F_r$. Moreover, $x(\cdot)$ and $t^r\dot x(\cdot)$ are bounded, and
\begin{equation}\label{eq:integrability}
\int_{t_0}^{+\infty}
\bigl(t^r\|\dot x(t)\|^2+t^{3r}\|T_{\lambda_t}x(t)\|^2\bigr)\,dt
=\int_{t_0}^{+\infty}t^{-r}\bigl(\|v(t)\|^2+b(t)^2\bigr)\,dt<+\infty.
\end{equation}
\end{enumerate}
\end{proposition}
\begin{proof}
Fix $z\in S$. The bounds on $\Gamma_r$ and \eqref{eq:Gamma_prime_power}
give
$$
\chi_*\le\chi_r(t)\le1,\qquad
\dot\chi_r(t)=-\frac{a}{2m_a}\dot\Gamma_r(t)\chi_r(t)\le0.
$$
Moreover, $\Gamma_r(t)\to\gamma_+$ and $\chi_r(t)\to\chi_*$ as $t\to\infty$.  Now we prove the main assertions.

\ref{prop:power-energy1} The energy $\mathcal E_r^z$ lies between the
quadratic forms
$$
\frac12\bigl(\|u\|^2+2a\langle u,w\rangle+a\gamma_\mp\|w\|^2\bigr)
$$
evaluated at $(u,w)=(t^r\dot x(t),x(t)-z)$. Applying Lemma~\ref{lem:quadform} we deduce \eqref{eq:anchored-energy-bounds} with the constants in
\eqref{eq:ma_Ma_power}. In particular $m_a>0$, since $a<\gamma_-$.
Since $v(t)=t^r\dot x(t)$, differentiation of \eqref{eq:energy_anchored} gives
$$
\begin{aligned}
\dot{\mathcal E}_r^z(t)
=\langle v(t),\dot v(t)\rangle
 +a\langle\dot v(t),x(t)-z\rangle+at^{-r}\|v(t)\|^2 +a\Gamma_r(t)t^{-r}\langle x(t)-z,v(t)\rangle
 +\frac a2\dot\Gamma_r(t)\|x(t)-z\|^2.
\end{aligned}
$$
Substituting $\dot v(t)=-t^{-r}(\Gamma_r(t)v(t)+B_tx(t))$ cancels the two terms
containing $\Gamma_r(t)\langle v(t),x(t)-z\rangle$ and yields
\eqref{eq:Eprime_anchored}. Now, it follows from Lemma~\ref{lem:rescaled} that
$\langle x-z,B_tx\rangle\ge c\|B_tx\|^2$. Consequently
$$
\dot{\mathcal E}_r^z(t)
\le-t^{-r}\Bigl[(\gamma_--a)\|v(t)\|^2
 +\langle v(t),B_tx(t)\rangle+ac\|B_tx(t)\|^2\Bigr]
 +\frac a2\dot\Gamma_r(t)\|x(t)-z\|^2.
$$
Once again applying Lemma~\ref{lem:quadform}, the bracket is bounded by
$\delta_a\bigl(\|v(t)\|^2+b(t)^2\bigr)$ with $\delta_a=\lambda_->0$ because \eqref{eq:a_power}, for $\delta_a$ defined in \eqref{eq:delta_power}. Therefore
\begin{equation}
\dot{\mathcal E}_r^z(t)
\le-\delta_a t^{-r}\bigl(\|v(t)\|^2+b(t)^2\bigr)
 +\frac a2\dot\Gamma_r(t)\|x(t)-z\|^2.\notag
\end{equation}
The last term satisfies
\begin{equation}\label{eq:Gamma_term_bound}
\frac a2\dot\Gamma_r(t)\|x(t)-z\|^2
\le\frac{a}{2m_a}\dot\Gamma_r(t)\mathcal E_r^z(t),
\end{equation}
because $\dot\Gamma_r(t)\ge0$ and
$m_a\|x(t)-z\|^2\le\mathcal E_r^z(t)$ by \eqref{eq:anchored-energy-bounds}. Hence the product rule gives
\[
\begin{aligned}
\dot{\mathcal F}_r^z(t)
&=\chi_r(t)\left(\dot{\mathcal E}_r^z(t)
 -\frac{a}{2m_a}\dot\Gamma_r(t)\mathcal E_r^z(t)\right)\\
&\le-\delta_a\chi_r(t) t^{-r}(\|v(t)\|^2+b(t)^2)
 +\frac a2\chi_r(t)\dot\Gamma_r(t)
       \left(\|x(t)-z\|^2-\frac{\mathcal E_r^z(t)}{m_a}\right)\\
&\le-\delta_a\chi_r(t) t^{-r}(\|v(t)\|^2+b(t)^2).
\end{aligned}
\]
This proves \eqref{eq:anchored-energy-diss}.

\ref{prop:power-energy2} Fix $t\ge t_0$ and put
$w(t):=x(t)+v(t)/\Gamma_r(t)$, which is well defined since
$\Gamma_r(t)\ge\gamma_->0$. Completing the square gives
\begin{equation}
\mathcal E_r^z(t)
=\frac12\left(1-\frac a{\Gamma_r(t)}\right)\|v(t)\|^2
 +\frac{a\Gamma_r(t)}2\|w(t)-z\|^2.\notag
\end{equation}
The set $S$ is nonempty, closed and convex
\cite[Proposition~23.39]{BC17}. Thus the over $z \in S$ is attained at
$\widehat p_t=P_Sw(t)$, and
\[
\mathcal E_r(t)=\mathcal E_r^{\widehat p_t}(t)
=\frac12\left(1-\frac a{\Gamma_r(t)}\right)\|v(t)\|^2
 +\frac{a\Gamma_r(t)}2\dist(w(t),S)^2.
\]
Since $x(\cdot),v(\cdot),\Gamma_r(\cdot)$ are $C^1$ and $\frac12\dist(\cdot,S)^2$ is
continuously Fr\'echet differentiable, both $\mathcal E_r$ and
$\mathcal F_r$ are $C^1$. Taking the infimum over $z\in S$ in
\eqref{eq:anchored-energy-bounds} proves \eqref{eq:power_energy_equiv}.

To prove \eqref{eq:power_energy_diss}, fix $\widehat p_t$ and let $h>0$. Since
$\mathcal F_r(t)=\mathcal F_r^{\widehat p_t}(t)$ and
$\mathcal F_r(t+h)\le\mathcal F_r^{\widehat p_t}(t+h)$,
\begin{equation}\label{e:boundderivative}
\frac{\mathcal F_r(t+h)-\mathcal F_r(t)}h
\le\frac{\mathcal F_r^{\widehat p_t}(t+h)-\mathcal F_r^{\widehat p_t}(t)}h.
\end{equation}
Letting $h\downarrow0$ and applying \eqref{eq:anchored-energy-diss} to
the fixed anchor $\widehat p_t$ yields \eqref{eq:power_energy_diss}.

\ref{prop:power-energy3} The inequalities
\eqref{eq:anchored-energy-diss} and \eqref{eq:power_energy_diss} show
that $\mathcal F_r^z$ and $\mathcal F_r$ are nonincreasing. For any
fixed $z\in S$, \eqref{eq:anchored-energy-bounds} gives
$$
t^{2r}\|\dot x(t)\|^2+\|x(t)-z\|^2
\le\frac{\mathcal F_r^z(t)}{m_a\chi_*}
\le\frac{\mathcal F_r^z(t_0)}{m_a\chi_*}.
$$
Thus $x(\cdot)$ and $t^r\dot x(\cdot)$ are bounded. Integrating
\eqref{eq:power_energy_diss} over $[t_0,t]$ gives
$$
\delta_a\chi_*\int_{t_0}^t
\tau^{-r}\bigl(\|v(\tau)\|^2+b(\tau)^2\bigr)\,d\tau
\le\mathcal F_r(t_0)-\mathcal F_r(t)\le\mathcal F_r(t_0).
$$
Letting $t\to+\infty$ proves \eqref{eq:integrability}.
\end{proof}

For later use we record what the weighted energies control in terms of the velocity and the Yosida residual.

\begin{remark}
Proposition~\ref{prop:power-energy} and $\chi_*\le\chi_r\le1$ give, for
all $t\ge t_0$ and $z\in S$,
\begin{equation}\label{eq:energy-t}
\begin{aligned}
m_a\chi_*\bigl(t^{2r}\|\dot x(t)\|^2+\|x(t)-z\|^2\bigr)
&\le\mathcal F_r^z(t)
\le M_a\bigl(t^{2r}\|\dot x(t)\|^2+\|x(t)-z\|^2\bigr),\\[1mm]
m_a\chi_*\bigl(t^{2r}\|\dot x(t)\|^2+d(t)^2\bigr)
&\le\mathcal F_r(t)
\le M_a\bigl(t^{2r}\|\dot x(t)\|^2+d(t)^2\bigr),\\[1mm]
\dot{\mathcal F}_r(t)
&\le-\delta_a\chi_r(t)
 \bigl(t^r\|\dot x(t)\|^2+t^{3r}\|T_{\lambda_t}x(t)\|^2\bigr).
\end{aligned}
\end{equation}
An estimate for $\mathcal F_r$ controls the weighted velocity and the distance to
$S$, while the anchored energies retain information relative to each
individual zero.
\end{remark}

\subsection{Weak and strong convergence}
The energy estimates allow us to apply Opial's lemma and
establish weak convergence without any subregularity assumption.
\begin{proposition}\label{prop:anchored}
Under the assumptions of Proposition~\ref{prop:power-energy}, the solution
$x(\cdot)$ of \eqref{eq:power_HB} is bounded, $t^{r}\|\dot x(t)\|\to0$, and there
exists $x_\infty\in S$ such that $x(t)\rightharpoonup x_\infty$ weakly as
$t\to+\infty$.
\end{proposition}
\begin{proof}
Recall that by Proposition~\ref{prop:power-energy}.\ref{prop:power-energy3}, $x(\cdot)$ and $v(\cdot)=t^r\dot x(\cdot)$ are bounded, and
$$
\int_{t_0}^{+\infty}t^{-r}\bigl(\|v(t)\|^2+b(t)^2\bigr)\,dt<+\infty.
$$
Hence, by \eqref{eq:power_log_system}, we obtain
$$
\begin{aligned}
\lim_{t \to + \infty} \|v(t)\|^2 - \|v(t_0)\|^2 \leq \int _{t_0}^{+\infty}\left|\frac{d}{dt}\|v(t)\|^2\right|
&=\int _{t_0}^{+\infty}2t^{-r}\left|\langle v(t),\Gamma_r(t)v(t)+B_tx(t)\rangle\right|\\
&\le\int _{t_0}^{+\infty} 2t^{-r}\bigl(\gamma_+\|v(t)\|^2+\|v(t)\|b(t)\bigr)\\
&\le \int _{t_0}^{+\infty} t^{-r}\bigl((2\gamma_++1)\|v(t)\|^2+b(t)^2\bigr)<+\infty.
\end{aligned}
$$
Then, $\|v(t)\|^2$ has a finite
limit. Moreover, since $\int_{t_0}^{+\infty}t^{-r}\|v(t)\|^2\,dt<+\infty$ and
$\int_{t_0}^{+\infty}t^{-r}\,dt=+\infty$, this limit is zero. Thus
\begin{equation}\label{eq:Xprime-zero}
\lim_{t\to+\infty}t^r\|\dot x(t)\|
=\lim_{t\to+\infty}\|v(t)\|=0.
\end{equation}

We now verify the two hypotheses of Lemma~\ref{lm:Opial}. Let $z\in S$,
from \eqref{eq:energy_anchored}, we have
$$
\mathcal F_r^z(t) =\chi_r(t)\left[\frac12\|v(t)\|^2+a\langle v(t),x(t)-z\rangle +\frac{a\Gamma_r(t)}{2}\|x(t)-z\|^2\right].
$$
The first two terms in brackets tend to zero by
\eqref{eq:Xprime-zero} and boundedness. Also
$\chi_r(t)\to\chi_*$ and $\Gamma_r(t)\to\gamma_+>0$. Since
$\mathcal F_r^z$ is nonincreasing and nonnegative, it has a finite
limit, and the identity above gives
\begin{equation}\label{eq:xzlimit}
    \lim_{t\to+\infty}\frac12\|x(t)-z\|^2 = \frac{1}{a\chi_*\gamma_+} \lim_{t\to+\infty}\mathcal F_r^z(t) \in [0,+\infty[.
\end{equation}
This proves the first hypothesis.

For the second hypothesis, let $t_n\to+\infty$ be such that
$x(t_n)\rightharpoonup\bar x$. Choose $u_n>t_n$ satisfying
$\int_{t_n}^{u_n}\tau^{-r}\,d\tau=1$, which is possible since this
integral diverges at infinity. Since
$B_tx(t)=-t^r\dot v(t)-\Gamma_r(t)v(t)$ by \eqref{eq:power_log_system},  $b(t) = \|B_t(x(t))\|$ is continuous.
Therefore, there exists
$\tau_n\in[t_n,u_n]$ such that
$$
b(\tau_n)^2 \le \int_{t_n}^{u_n}\tau^{-r}b(\tau)^2\,d\tau \le\int_{t_n}^{\infty}\tau^{-r}b(\tau)^2\,d\tau \longrightarrow0.
$$
On the other hand, given $h \in \Ha$, by Cauchy--Schwarz inequality and \eqref{eq:integrability} we have
$$
\begin{aligned}
|\langle x(\tau_n)-x(t_n),h\rangle|
& \leq \int_{t_n}^{\tau_n}|\langle \dot x(s), h\rangle|, ds\\
& \leq \|h\|\int_{t_n}^{\tau_n}\| \dot x(s)\| ds\\
&\le \|h\|\left(\int_{t_n}^{\tau_n}s^{-r}\,ds\right)^{1/2}
             \left(\int_{t_n}^{\tau_n}s^r\|\dot x(s)\|^2\,ds\right)^{1/2}\\
&\le \|h\|\left(\int_{t_n}^{\infty}s^r\|\dot x(s)\|^2\,ds\right)^{1/2}
\longrightarrow0.
\end{aligned}
$$
 Hence, for every fixed $h\in\Ha$, $\langle x(\tau_n)-x(t_n),h\rangle\to0$,
that is, $x(\tau_n)-x(t_n)\rightharpoonup0$. Consequently,
$$
\langle x(\tau_n),h\rangle
=\langle x(t_n),h\rangle+\langle x(\tau_n)-x(t_n),h\rangle
\longrightarrow\langle\bar x,h\rangle,
$$
 and therefore $x(\tau_n)\rightharpoonup\bar x$. 
We have
$\|x(\tau_n)-J_{\lambda_{\tau_n}T}x(\tau_n)\|=cb(\tau_n)\to0$, thus, $J_{\lambda_{\tau_n}T}x(\tau_n)\rightharpoonup\bar x$ and
\[
\|T_{\lambda_{\tau_n}}x(\tau_n)\|=\tau_n^{-2r}b(\tau_n)\le t_0^{-2r}b(\tau_n)\longrightarrow0.
\]
It follows from Lemma~\ref{lem:yosida}.\ref{lem:yosida1} that, for every $n \in \N$,  $T_{\lambda_{\tau_n}}x(\tau_n)\in T(J_{\lambda_{\tau_n}T}x(\tau_n))$. Hence, the
weak--strong sequential closedness of the graph of $T$
\cite[Proposition~20.38(ii)]{BC17} gives $(\bar x,0)\in\gph T$ and
therefore $\bar x\in S$.
Lemma~\ref{lm:Opial} yields $x(t)\rightharpoonup x_\infty\in S$.
Finally, $\|\dot x(t)\|=t^{-r}\|v(t)\|\le t_0^{-r}\|v(t)\|\to0$.
\end{proof}
\begin{remark}
For $0\le r<1$, the weak convergence in Proposition~\ref{prop:anchored}
also follows from \cite[Corollary~3.4]{AC18}, with exponents $-r$ and
$2r$ in the notation of that paper. The condition required there is
$c\alpha^2>1$, which follows from \eqref{eq:power_parameter}. Items
(i) and (ii) of that corollary give the two integrals in
\eqref{eq:integrability}, so the argument leading to
\eqref{eq:Xprime-zero} also yields $t^r\|\dot x(t)\|\to0$.\\
The proof above uses the same energy for all $r\in[0,1]$. At $r=1$,
\cite[Corollary~3.5]{AC18} requires $\alpha>2$ and
$c>1/[\alpha(\alpha-2)]$; with $c=(1+\varepsilon)/\alpha^2$, this is
the condition $\varepsilon>2/(\alpha-2)$ of \cite[Theorem~2.1]{AP19}.
Here $c(\alpha-1)^2>1$ also allows $1<\alpha\le2$ and, for $\alpha>2$,
gives a smaller threshold on $c$, since
$\alpha(\alpha-2)=(\alpha-1)^2-1$.
\end{remark}

The weak limit provided by the previous proposition identifies the zero at which we will impose subregularity. Under this assumption, the next result establishes strong convergence to that limit point

\begin{proposition}\label{lem:power-weak-strong}
Suppose that the assumptions of Proposition~\ref{prop:power-energy} hold,
and let $x_\infty\in S$ be the weak limit of $x(\cdot)$ given by
Proposition~\ref{prop:anchored}. If $T$ is metrically $q$-subregular at
$x_\infty$ for some $q>0$, then $x(t)\to x_\infty$ strongly as
$t\to+\infty$.
\end{proposition}
\begin{proof}
Let $\kappa,\rho>0$ be the constants in \eqref{eq:msr} at
$\bar x=x_\infty$. By \eqref{eq:xzlimit}, there exists $\ell \in 
[0,+\infty[$ such that $\|x(t)-x_\infty\| \to \ell$ as $t \to +\infty$.
We must prove that $\ell=0$. Since
$R:=\sup_{t\ge t_0}\|x(t)-x_\infty\|<+\infty$, choose
$\tau\in\,]0,1[$ with $\tau R<\rho$. From \eqref{eq:integrability}
and $\int_{t_0}^{+\infty}t^{-r}\,dt=+\infty$, we have
$\liminf_{t\to\infty}b(t)=0$. Thus there are $t_n\to+\infty$ such that
$b(t_n)\to0$. Set
\[
x_n:=x(t_n),\qquad B_n:=B_{t_n},\qquad
z_n:=x_\infty+\tau(x_n-x_\infty).
\]
Then $\|z_n-x_\infty\|\le\tau R<\rho$. By Lemma~\ref{lem:rescaled}, for every $n \in \N$,
$B_n$ is $c$-cocoercive and $B_nx_\infty=0$. Applying cocoercivity to
$(z_n,x_n)$ and $(z_n,x_\infty)$ gives
\begin{align*}
c\|B_nz_n-B_nx_n\|^2
&\le-(1-\tau)\langle B_nz_n-B_nx_n,x_n-x_\infty\rangle,\\
c\|B_nz_n\|^2
&\le\tau\langle B_nz_n,x_n-x_\infty\rangle.
\end{align*}
Multiply the first inequality by $\tau$ and the second by $1-\tau$.
Adding them cancels the terms involving $B_nz_n$ on the right and yields
\begin{equation*}
\begin{aligned}
c\bigl[\tau\|B_nz_n-B_nx_n\|^2+(1-\tau)\|B_nz_n\|^2\bigr]
&\le\tau(1-\tau)\langle B_nx_n,x_n-x_\infty\rangle\\
&\le\tau(1-\tau)R\,b(t_n)\longrightarrow0.
\end{aligned}
\end{equation*}
Hence $\|B_nz_n\|\to0$. 
Fix $n \in \N$. Since the resolvent is nonexpansive and
fixes $x_\infty$, we have 
$\|J_{\lambda_{t_n}T}z_n-x_\infty\|\le\|z_n-x_\infty\|<\rho$. Thus, $J_{\lambda_{t_n}T}z_n \in B(x_{\infty},\rho)$. 
In view of $t_n^{-2r}B_nz_n\in T(J_{\lambda_{t_n}T}z_n)$, applying the $q$-subregularity \eqref{eq:msr} to $J_{\lambda_{t_n}T}z_n$ gives
\[
\dist(J_{\lambda_{t_n}T}z_n,S)
\le\kappa\,\dist(0,T(J_{\lambda_{t_n}T}z_n))^q
\le\kappa\,t_n^{-2rq}\|B_nz_n\|^q.
\]
Moreover, the identity $z_n-J_{\lambda_{t_n}T}z_n=cB_nz_n$ yields
\begin{equation}\label{eq:radial-gap}
\begin{aligned}
\dist(z_n,S)
&\le\|z_n-J_{\lambda_{t_n}T}z_n\|+\dist(J_{\lambda_{t_n}T}z_n,S)\\
&\le c\|B_nz_n\|+\kappa t_0^{-2rq}\|B_nz_n\|^q\longrightarrow0.
\end{aligned}
\end{equation}
Now, let $p_n:=P_Sz_n\in S$. For each fixed $n$, Proposition~\ref{prop:power-energy}.\ref{prop:power-energy3} yields
\begin{equation}\label{eq:radial-energy}
\mathcal F_r^{p_n}(t_n)
\ge\lim_{t\to+\infty}\mathcal F_r^{p_n}(t).
\end{equation}
To compute this limit, note that $\chi_r(t)\to\chi_*$,
$\Gamma_r(t)\to\gamma_+$ and $v(t)\to0$ as $t\to +\infty$. Since
$x(t)\rightharpoonup x_\infty$ and $p_n$ is fixed,
\[
\begin{aligned}
\|x(t)-p_n\|^2
&=\|x(t)-x_\infty\|^2
 +2\langle x(t)-x_\infty,x_\infty-p_n\rangle+\|x_\infty-p_n\|^2\longrightarrow\ell^2+\|x_\infty-p_n\|^2.
\end{aligned}
\]
Thus \eqref{eq:energy_anchored} gives
\begin{equation}\label{eq:radial-energy2}
\lim_{t\to+\infty}\mathcal F_r^{p_n}(t)
=\frac{a\chi_*\gamma_+}{2}
 \bigl(\ell^2+\|x_\infty-p_n\|^2\bigr).
\end{equation}
Now let $n\to+\infty$. By \eqref{eq:radial-gap},
$\|z_n-p_n\|\to0$. Since
$z_n-x_\infty=\tau(x_n-x_\infty)$ and
$x_n-z_n=(1-\tau)(x_n-x_\infty)$, it follows that
\[
\|x_\infty-p_n\|\longrightarrow\tau\ell,\qquad
\|x_n-p_n\|\longrightarrow(1-\tau)\ell.
\]
In particular $(x_n-p_n)$ is bounded. Since $v(t_n)\to0$,
\begin{equation}\label{eq:radial-energy3}
\begin{aligned}
\mathcal E_r^{p_n}(t_n)
&=\frac12\|v(t_n)\|^2+a\langle v(t_n),x_n-p_n\rangle
 +\frac{a\Gamma_r(t_n)}2\|x_n-p_n\|^2 \longrightarrow\frac{a\gamma_+}{2}(1-\tau)^2\ell^2.
\end{aligned}
\end{equation}
As $\chi_r(t_n)\to\chi_*$, passing to the limit in
\eqref{eq:radial-energy} using \eqref{eq:radial-energy2} and
\eqref{eq:radial-energy3} yields
\[
\frac{a\chi_*\gamma_+}{2}(1-\tau)^2\ell^2
\ge\frac{a\chi_*\gamma_+}{2}(1+\tau^2)\ell^2.
\]
This is equivalent to $-2\tau\ell^2\ge0$. Since $\tau>0$, we conclude
that $\ell=0$ and hence $x(t)\to x_\infty$ strongly as $t\to +\infty$.
\end{proof}
\begin{remark}
The hypothesis of Proposition~\ref{lem:power-weak-strong} is imposed at
the weak limit, which is not known in advance. When $T$ is metrically $q$-subregular at each point of $S$, it holds for every
trajectory,
with constants that may depend on the point. In that case, the conclusions of
Theorem~\ref{thm:power-rates} hold for every initial pair
$(x_0,v_0)$. This is the case, for example, when $T$ is
strongly monotone, when \eqref{eq:AP-growth} holds
(Remark~\ref{rmk:AP-growth}), and when the graph of $T$ is a finite union of polyhedral convex sets.
In addition, the proof uses the error bound only to obtain $\dist(z_n,S)\to0$, thus, the
conclusion remains valid if \eqref{eq:msr} is replaced by
$\dist(y,S)\le\varphi(\dist(0,T(y)))$ for $y\in B(x_\infty,\rho)$, where
$\varphi(s)\to0$ as $s\downarrow0$.
\end{remark}
\subsection{Convergence rates}

Strong convergence ensures that the resolvent points eventually remain in the neighborhood where the local error bound holds. Combining this bound with the energy estimates in Proposition~\ref{prop:power-energy}, we obtain rates of convergence to the limiting zero and corresponding decay estimates for the velocity and the Yosida residual.
\begin{theorem}
\label{thm:power-rates}
Suppose that the hypotheses of Proposition~\ref{prop:power-energy} hold, and
let $x_\infty\in S$ be the weak limit of $x(\cdot)$ given by
Proposition~\ref{prop:anchored}. Assume that $T$ is metrically
$q$-subregular at $x_\infty$ for some $q>0$, that is, there exist
$\kappa,\rho>0$ such that
\begin{equation}\label{eq:qsubreg_power}
\dist(z,S)\le\kappa\,\dist(0,T(z))^q,
\qquad z\in B(x_\infty,\rho).
\end{equation}
Since $x(t)\to x_\infty$ strongly (Proposition~\ref{lem:power-weak-strong})
and $t^r\|\dot x(t)\|\to0$ (Proposition~\ref{prop:anchored}), there exists
$t_1\ge t_0$ such that
\begin{equation}\label{eq:entry_power}
t_1^{2r}\|\dot x(t_1)\|^2+\|x(t_1)-x_\infty\|^2
<\frac{m_a\chi_*}{M_a}\,\rho^2 .
\end{equation}
Fix such a $t_1$. Then the following estimates hold; the implicit constants
depend on $\kappa$, $\rho$, $t_1$ and the trajectory.
\begin{enumerate}
    \item\label{thm:power-rates1}
Suppose that $q\ge1$, define $\Phi_r$ as in \eqref{eq:Phi_r}, and
\begin{equation}\label{eq:omega_explicit}
\omega:=
\frac{\delta_a}{M_a}
\min\{1,C_q^{-2}\},
\qquad
C_q:=c+\kappa\, t_1^{-2rq}\left(\frac{\rho}{c}\right)^{\,q-1}.
\end{equation}
Then,
\begin{equation}\label{eq:rate_power_qge1}
\|x(t)-x_\infty\|
=
\mathcal O\left(e^{-\frac{\omega}{2}\Phi_r(t)}\right).
\end{equation}
\item\label{thm:power-rates2} Suppose $0<q<1$ and $0\le r<1$ and define
\begin{equation}\label{eq:theta_rq}
\theta_{r,q}:=\frac{q(1+3r)}{2(1-q)}.
\end{equation}
Then,
\begin{equation}\label{eq:rate_power_qless1}
\|x(t)-x_\infty\|=\mathcal O(t^{-\theta_{r,q}}).
\end{equation}
\item\label{thm:power-rates3} Suppose $0<q<1$ and $r=1$, and define
\begin{equation}\label{eq:theta_endpoint_power}
\nu_1:=\frac{\delta_a}{2M_a\max\{1,2c^2\}},\qquad
\theta_*:=\min\Bigl\{\frac{\nu_1}{2},\,\frac{2q}{1-q}\Bigr\}.
\end{equation}
Then,
\begin{equation}\label{eq:rate_powerqless1r1}
\|x(t)-x_\infty\|=\mathcal O(t^{-\theta_*}).
\end{equation}
\end{enumerate}
\end{theorem}

\begin{proof}
Before to analyze the three cases, we present the following estimates that will be used later. For $t \geq 0$, define $y(t):=J_{ct^{2r}T}x(t)$, and note that $x(t)-y(t)=cB_tx(t)$.
By \eqref{eq:power_energy_equiv} and $\chi_r\ge\chi_*$,
\begin{equation}\label{eq:F-controls}
t^{2r}\|\dot x(t)\|^2+d(t)^2
\le\frac{\mathcal E_r(t)}{m_a}
\le\frac{\mathcal F_r(t)}{m_a\chi_*}.
\end{equation}
For $t\ge t_1$, \eqref{eq:energy-t}, the monotonicity of $\mathcal F_r^{x_\infty}$, and \eqref{eq:entry_power} gives
\begin{equation}\label{eq:localizationstep}
\begin{aligned}
\|x(t)-x_\infty\|^2
&\le\frac{\mathcal F_r^{x_\infty}(t_1)}{m_a\chi_r(t)}\le\frac{M_a}{m_a\chi_*}
 \bigl(t_1^{2r}\|\dot x(t_1)\|^2+\|x(t_1)-x_\infty\|^2\bigr)
<\rho^2.
\end{aligned}
\end{equation}
By Lemma~\ref{lem:yosida}.\ref{lem:yosida3} we have $\|y(t)-x_\infty\|\le\|x(t)-x_\infty\|<\rho$. Thus the local
subregularity estimate applies at $y(t)$ for every $t\ge t_1$. Similarly, it follows from Lemma~\ref{lem:yosida}.\ref{lem:yosida5} and \eqref{eq:def_energia_d_b} that
\begin{equation}\label{eq:gap_lower_power}
cb(t)=\|x(t)-y(t)\|\le d(t).
\end{equation}
Moreover, by Lemma~\ref{lem:rescaled}, $t^{-2r}B_tx(t)\in T(y(t))$, thus, \eqref{eq:qsubreg_power} gives
\begin{equation}
\dist(y(t),S)\le\kappa\,\dist(0,T(y(t)))^q
\le\kappa t^{-2rq}b(t)^q.\notag
\end{equation}
Using triangle inequality, \eqref{eq:gap_lower_power} and the latter relation, it yield
\begin{equation}\label{eq:gap_power}
cb(t)\le d(t)\le cb(t)+\kappa t^{-2rq}b(t)^q,\qquad t\ge t_1.
\end{equation}
Now fix $t\ge t_0$ and set $p_t=P_Sx(t)$.
For every $s\ge t$, \eqref{eq:energy-t} and the non-increasing property
of $\mathcal F_r^{p_t}$ give
\[
\begin{aligned}
m_a\chi_*\|x(s)-p_t\|^2
\le\mathcal F_r^{p_t}(s)
\le\mathcal F_r^{p_t}(t)\le M_a\bigl(t^{2r}\|\dot x(t)\|^2+d(t)^2\bigr).
\end{aligned}
\]
Since $x(s)\rightharpoonup x_\infty$ and the norm is weakly lower
semicontinuous, letting $s\to+\infty$ yields
\[
\|x_\infty-p_t\|
\le\sqrt{\frac{M_a}{m_a\chi_*}}\,
\bigl(t^{2r}\|\dot x(t)\|^2+d(t)^2\bigr)^{1/2}.
\]
Because $\|x(t)-p_t\|=d(t)$, triangle inequality now gives
\begin{equation}\label{eq:strong_rate_power}
\|x(t)-x_\infty\|\le
\left(1+\sqrt{\frac{M_a}{m_a\chi_*}}\right)
\bigl(t^{2r}\|\dot x(t)\|^2+d(t)^2\bigr)^{1/2}.
\end{equation}
Now we estimate the reduced energy in each of the three cases.

\ref{thm:power-rates1} Suppose $q\ge1$. From
\eqref{eq:gap_lower_power} and \eqref{eq:localizationstep},
$b(t)\le\rho/c$ for $t\ge t_1$. Hence \eqref{eq:gap_power} gives
\[
d(t)\le\left[c+\kappa t^{-2rq}(\rho/c)^{q-1}\right]b(t)
\le C_qb(t),
\]
where $C_q$ is defined in \eqref{eq:omega_explicit}. By
\eqref{eq:power_energy_equiv},
\[
\mathcal E_r(t)
\le M_a\bigl(\|v(t)\|^2+C_q^2b(t)^2\bigr)
\le M_a\max\{1,C_q^2\}\bigl(\|v(t)\|^2+b(t)^2\bigr).
\]
Multiplying by $\chi_r(t)$ and using \eqref{eq:power_energy_diss},
we obtain
\[
\dot{\mathcal F}_r(t)\le
-\delta_a\chi_r(t)t^{-r}\bigl(\|v(t)\|^2+b(t)^2\bigr)
\le-\omega t^{-r}\mathcal F_r(t),\qquad t\ge t_1.
\]
Gronwall's lemma and \eqref{eq:Phi_r} give
\[
\mathcal F_r(t)\le\mathcal F_r(t_1)
e^{-\omega\bigl(\Phi_r(t)-\Phi_r(t_1)\bigr)}.
\]
By \eqref{eq:F-controls},
\begin{equation}\label{eq:fdp}
d(t)^2+t^{2r}\|\dot x(t)\|^2
=\mathcal O\bigl(e^{-\omega\Phi_r(t)}\bigr)
\end{equation}
and \eqref{eq:rate_power_qge1} follows by combining \eqref{eq:fdp} with
\eqref{eq:strong_rate_power}.

\ref{thm:power-rates2} Suppose $0<q<1$ and $0\le r<1$. Define
$R(t):=\|v(t)\|^2+b(t)^2$. Squaring the upper bound in
\eqref{eq:gap_power}, we get
\[
d(t)^2\le2c^2b(t)^2+2\kappa^2t^{-4rq}b(t)^{2q}.
\]
Thus \eqref{eq:power_energy_equiv} implies
\begin{equation}\label{eq:F_R_power}
\mathcal E_r(t)\le M_a\,R(t)\le A_1R(t)+A_2t^{-4rq}R(t)^q,
\qquad A_1:=M_a\max\{1,2c^2\},\quad A_2:=2M_a\kappa^2.
\end{equation}
If $R(t)\ge\mathcal E_r(t)/(2A_1)$, \eqref{eq:R_lower_power} holds immediately. Otherwise $A_1R(t)<\mathcal E_r(t)/2$,
and \eqref{eq:F_R_power} gives $R(t)>(2A_2)^{-1/q}\,t^{4r}\,\mathcal E_r(t)^{1/q}$. 
In both cases,
\begin{equation}\label{eq:R_lower_power}
R(t)\ge\min\Bigl\{\frac{\mathcal E_r(t)}{2A_1},\,
(2A_2)^{-1/q}t^{4r}\mathcal E_r(t)^{1/q}\Bigr\}.
\end{equation}
Since $\mathcal F_r=\chi_r\mathcal E_r$ and $\chi_r^{1-1/q}\ge1$ because $0\le\chi_r\le 1$, we have
$\chi_r(t) \mathcal E_r(t)^{1/q}=\chi_r(t)^{1-1/q}\mathcal F_r(t)^{1/q}\ge\mathcal F_r(t)^{1/q}$.
Combining \eqref{eq:power_energy_diss} and \eqref{eq:R_lower_power}
therefore gives
\begin{equation}\label{eq:scalar_power}
\dot{\mathcal F}_r(t)
\le-\min\bigl\{\nu_1t^{-r}\mathcal F_r(t),\,\nu_2t^{3r}\mathcal F_r(t)^{1/q}\bigr\},
\qquad t\ge t_1,
\end{equation}
with $\nu_1$ as in \eqref{eq:theta_endpoint_power} and
$\nu_2:=\delta_a(2A_2)^{-1/q}$.

For $r<1$, we will show that there exists $t_3\ge t_1$ such that the minimum in \eqref{eq:scalar_power} is equal to $t^{3r}\mathcal F_r(t)^{1/q}$ for all $t\ge t_3$.
If $\mathcal F_r$ vanishes at a finite time, the non-increasing property implies that
it vanishes afterwards, and the assertion follows from
\eqref{eq:F-controls} and \eqref{eq:strong_rate_power}. Otherwise set
 $Y(t):=\mathcal F_r(t)^{1-1/q}$. Since $1-1/q <0$,
\eqref{eq:scalar_power} yields
\begin{equation}\label{eq:scalar_power_rless1}
\dot Y(t)\ge a_0\min\{t^{-r}Y(t),\,t^{3r}\},
\qquad a_0:=(1/q-1)\min\{\nu_1,\nu_2\}>0.
\end{equation}
Choose $t_2\ge t_1$ such that $a_0t^{1-r}\ge8r$ for every $t\ge t_2$, and
set $Z(t):=t^{-4r}Y(t)>0$. Note that $Z(t)\le1$ if and only if
$t^{-r}Y(t)\le t^{3r}$, that is, if and only if the minimum in
\eqref{eq:scalar_power_rless1} is $t^{-r}Y(t)$. Hence, for every $t\ge t_2$
such that $Z(t)\le1$, we have $\dot Y(t)\ge a_0t^{-r}Y(t)=a_0t^{3r}Z(t)$,
and therefore
\begin{equation}\label{eq:Z_growth}
\dot Z(t)=t^{-4r}\dot Y(t)-\frac{4r}{t}Z(t)
\ge t^{-r}\bigl(a_0-4rt^{r-1}\bigr)Z(t)
\ge\frac{a_0}{2}t^{-r}Z(t)>0 .
\end{equation}
We now show that there exists $t_3\ge t_2$ such that $Z(t)\ge1$ for every
$t\ge t_3$. First, $Z$ cannot remain below one on $[t_2,+\infty[$.
Indeed, otherwise \eqref{eq:Z_growth} would hold for every $t\ge t_2$, and
integrating it would give
\[
Z(t)\ge Z(t_2)\exp\!\left(\frac{a_0}{2}\int_{t_2}^t u^{-r}\,du\right)
\longrightarrow+\infty,
\]
which is a contradiction. Hence, there exists $t_3\ge t_2$ such that
 $Z(t_3)\ge1$. Second, by \eqref{eq:Z_growth}, $\dot Z(t)>0$ whenever $t\ge t_2$ and
$Z(t)=1$. Hence, $Z$ cannot cross the level one downwards, and
$Z(t)\ge1$ for every $t\ge t_3$.
Consequently, $Y(t)\ge t^{4r}$ for every $t\ge t_3$, and
\eqref{eq:scalar_power_rless1} gives $\dot Y(t)\ge a_0t^{3r}$ for
$t\ge t_3$. Integrating this inequality and using $Y(t_3)>0$, we obtain
\[
Y(t)\ge\frac{a_0}{1+3r}\bigl(t^{1+3r}-t_3^{1+3r}\bigr)
\ge\frac{a_0}{2(1+3r)}\,t^{1+3r},
\qquad t\ge2^{1/(1+3r)}t_3 .
\]
Since $\mathcal F_r=Y^{-q/(1-q)}$ and
$\frac{q(1+3r)}{1-q}=2\theta_{r,q}$,
we obtain
\begin{equation}\label{eq:F_polynomial_power}
\mathcal F_r(t)\le\Bigl(\frac{2(1+3r)}{a_0}\Bigr)^{\frac{q}{1-q}}t^{-2\theta_{r,q}},
\qquad t\ge2^{1/(1+3r)}t_3 .
\end{equation}
Inserting \eqref{eq:F_polynomial_power} in \eqref{eq:F-controls} gives
\begin{equation}\label{eq:ratedX}
d(t)^2+t^{2r}\|\dot x(t)\|^2=\mathcal O(t^{-2\theta_{r,q}}).
\end{equation}
It follows that, \eqref{eq:ratedX} and
\eqref{eq:strong_rate_power} give \eqref{eq:rate_power_qless1}.

\ref{thm:power-rates3} Suppose $r=1$ and $0<q<1$. Since the derivation of
\eqref{eq:scalar_power} uses only $0<q<1$, we also have
\begin{equation}\label{eq:scalar_endpoint_power}
\dot{\mathcal F}_1(t)\le-\min\bigl\{\nu_1t^{-1}\mathcal F_1(t),\,
\nu_2t^3\mathcal F_1(t)^{1/q}\bigr\},\qquad t\ge t_1.
\end{equation}
Recall that, by \eqref{eq:theta_endpoint_power}, we have
$0<2\theta_*\le\min\{\nu_1,4q/(1-q)\}$. We claim that
\begin{equation}\label{eq:F_exp_endpoint_power}
G(t):=(t/t_1)^{2\theta_*}\mathcal F_1(t)\le D,\qquad t\ge t_1,
\quad\text{where}\quad
D:=\max\bigl\{\mathcal F_1(t_1),\,(\nu_1t_1^{-4}/\nu_2)^{q/(1-q)}\bigr\}.
\end{equation}
First, note that $\nu_2t^3\mathcal F_1(t)^{1/q}>\nu_1t^{-1}\mathcal F_1(t)$
if and only if $\mathcal F_1(t)>(\nu_1t^{-4}/\nu_2)^{q/(1-q)}$. Hence, for
every $t\ge t_1$ satisfying this last inequality,
\eqref{eq:scalar_endpoint_power} yields
\begin{equation}\label{eq:linear_branch_endpoint}
\dot{\mathcal F}_1(t)\le-\nu_1t^{-1}\mathcal F_1(t).
\end{equation}
Now, suppose that $G(\bar t)>D$ for some $\bar t>t_1$, and let
$t_*:=\max\{s\in[t_1,\bar t]:G(s)\le D\}$, which exists because $G$ is
continuous and $G(t_1)=\mathcal F_1(t_1)\le D$. For every
$t\in\,]t_*,\bar t]$ we have $G(t)>D$, and therefore
\[
\mathcal F_1(t)>D\,(t/t_1)^{-2\theta_*}
\ge\bigl(\nu_1t_1^{-4}/\nu_2\bigr)^{\frac{q}{1-q}}(t/t_1)^{-\frac{4q}{1-q}}
=\bigl(\nu_1t^{-4}/\nu_2\bigr)^{\frac{q}{1-q}},
\]
where we used $t/t_1\ge1$ and $2\theta_*\le4q/(1-q)$. Thus
\eqref{eq:linear_branch_endpoint} holds on $]t_*,\bar t]$, and
\[
\dot G(t)=(t/t_1)^{2\theta_*}\Bigl(\dot{\mathcal F}_1(t)
+\frac{2\theta_*}{t}\mathcal F_1(t)\Bigr)
\le\frac{2\theta_*-\nu_1}{t}\,G(t)\le0,
\qquad t\in\,]t_*,\bar t],
\]
where the last inequality follows from $2\theta_*\le\nu_1$. Hence
$G(\bar t)\le G(t_*)\le D$, which is a contradiction. This proves
\eqref{eq:F_exp_endpoint_power}, and consequently
$\mathcal F_1(t)\le D\,t_1^{2\theta_*}\,t^{-2\theta_*}$ for every
$t\ge t_1$. Then, by \eqref{eq:F-controls}, we have
\begin{equation}\label{eq:ratecase3}
    t^{2}\|\dot x(t)\|+d(t)^2=\mathcal O(t^{-2\theta_*}),
\end{equation}
and
\eqref{eq:strong_rate_power} yields \eqref{eq:rate_powerqless1r1}.
\end{proof}
\begin{remark}
\begin{enumerate}
\item For $q\ge1$, the definition of $\Phi_r$ in \eqref{eq:Phi_r} gives
$e^{-\frac{\omega}{2}\Phi_r(t)}
=e^{\frac{\omega t_0^{1-r}}{2(1-r)}}\,e^{-\frac{\omega t^{1-r}}{2(1-r)}}$
for $0\le r<1$, and $e^{-\frac{\omega}{2}\Phi_1(t)}=(t/t_0)^{-\omega/2}$.
Thus, for $q\ge1$, the estimate \eqref{eq:rate_power_qge1} is
exponential when $r=0$, stretched exponential when $0<r<1$, and
polynomial when $r=1$.
\item Theorem~\ref{thm:power-rates} also yields rates for the velocity,
the Yosida residual, and the acceleration. Indeed, by
\eqref{eq:defv_B_t}, \eqref{eq:def_energia_d_b} and
\eqref{eq:gap_lower_power},
\[
\|x(t)-J_{ct^{2r}T}x(t)\|=c\,t^{2r}\|T_{ct^{2r}}x(t)\|=cb(t)\le d(t),
\]
and, by \eqref{eq:power_HB},
\[
\|\ddot x(t)\|^2\le2\alpha^2t^{-2r}\|\dot x(t)\|^2
+2\|T_{ct^{2r}}x(t)\|^2 .
\]
Combining these relations with \eqref{eq:fdp}, \eqref{eq:ratedX} and
\eqref{eq:ratecase3}, we obtain the rates collected in
Table~\ref{tab:rates}.
\item Under the growth condition \cite[Eq.~(82)]{AP19}, assumed for all
$x\in\Ha$, Attouch and Peypouquet prove for $r=1$ that
$\dist(x(t),S)\to0$, and that $x(t)$ converges strongly when $S$ is a
singleton \cite[Theorem~5.1]{AP19}, however, no rate was provided. By
Remark~\ref{rmk:AP-growth}, \eqref{eq:AP-growth} implies metric
subregularity with $q=1$ at every point of $S$. 
Table~\ref{tab:rates} gives $\|x(t)-x_\infty\|=\mathcal O(t^{-\omega/2})$. The rotation below satisfies our
hypothesis but not \eqref{eq:AP-growth}.
\end{enumerate}
\end{remark}
\begin{table}[ht] 
\centering
\renewcommand{\arraystretch}{1.6}
\setlength{\tabcolsep}{4pt}
\small
\begin{tabular}{ccccccc}
\toprule
$q$ & $r$ & $\|x(t)-x_\infty\|$ & $\|\dot x(t)\|$
& $\|x(t)-J_{ct^{2r}T}x(t)\|$ & $\|T_{ct^{2r}}x(t)\|$ & $\|\ddot x(t)\|$ \\
\midrule
\multirow{3}{*}{$q\ge1$}
& $r=0$ & $e^{-\frac{\omega}{2}t}$ & $e^{-\frac{\omega}{2}t}$
& $e^{-\frac{\omega}{2}t}$ & $e^{-\frac{\omega}{2}t}$
& $e^{-\frac{\omega}{2}t}$ \\
& $0<r<1$ & $e^{-\frac{\omega t^{1-r}}{2(1-r)}}$
& $t^{-r}e^{-\frac{\omega t^{1-r}}{2(1-r)}}$
& $e^{-\frac{\omega t^{1-r}}{2(1-r)}}$
& $t^{-2r}e^{-\frac{\omega t^{1-r}}{2(1-r)}}$
& $t^{-2r}e^{-\frac{\omega t^{1-r}}{2(1-r)}}$ \\
& $r=1$ & $t^{-\omega/2}$ & $t^{-1-\omega/2}$
& $t^{-\omega/2}$ & $t^{-2-\omega/2}$ & $t^{-2-\omega/2}$ \\
\midrule
\multirow{3}{*}{$0<q<1$}
& $r=0$ & $t^{-\frac{q}{2(1-q)}}$ & $t^{-\frac{q}{2(1-q)}}$
& $t^{-\frac{q}{2(1-q)}}$ & $t^{-\frac{q}{2(1-q)}}$
& $t^{-\frac{q}{2(1-q)}}$ \\
& $0<r<1$ & $t^{-\theta_{r,q}}$ & $t^{-r-\theta_{r,q}}$
& $t^{-\theta_{r,q}}$ & $t^{-2r-\theta_{r,q}}$ & $t^{-2r-\theta_{r,q}}$ \\
& $r=1$ & $t^{-\theta_*}$ & $t^{-1-\theta_*}$
& $t^{-\theta_*}$ & $t^{-2-\theta_*}$ & $t^{-2-\theta_*}$ \\
\bottomrule
\end{tabular}
\caption{Convergence rates under the assumptions of
Theorem~\ref{thm:power-rates}. Every entry is an $\mathcal O(\cdot)$
estimate as $t\to+\infty$, where $\omega$ is given by
\eqref{eq:omega_explicit}, $\theta_{r,q}$ by \eqref{eq:theta_rq}, and
$\theta_*$ by \eqref{eq:theta_endpoint_power}.}
\label{tab:rates}
\end{table}
As an illustrative example, we replicate the experiment of \cite[Section~6]{AP19}.
On $\Ha=\R^2$, let $A(x_1,x_2)=(-x_2,x_1)$ be the rotation of angle $\pi/2$.
The operator $A$ is maximally monotone and skew, i.e.,
$\langle Az,z\rangle=0$ for every $z\in\R^2$, and its Yosida approximation is
$$
A_\lambda=\frac{1}{1+\lambda^2}\bigl(\lambda I+A\bigr)
=\frac{1}{1+\lambda^2}\begin{pmatrix}\lambda&-1\\ 1&\lambda\end{pmatrix}.
$$
Since $\zer A=\{0\}$ and $\|Az\|=\|z\|$, the operator $A$ is metrically
subregular at $0$ with $q=1$, $\kappa=1$ and any radius $\rho>0$, whereas the
growth condition \eqref{eq:AP-growth} fails (see Remark~\ref{rmk:AP-growth}).
Hence Theorem~\ref{thm:power-rates}.\ref{thm:power-rates1} applies to every
trajectory of \eqref{eq:power_HB} with $T=A$. Since $\rho$ is arbitrary,
\eqref{eq:entry_power} holds with $t_1=t_0$, so that $C_q=c+t_0^{-2r}$ in
\eqref{eq:omega_explicit}, and
\begin{equation}\label{eq:num-rot-pred}
\|x(t)\|=\mathcal O\bigl(e^{-\frac{\omega}{2}\Phi_r(t)}\bigr),
\qquad
\omega=\frac{\delta_a}{M_a}\min\bigl\{1,(c+t_0^{-2r})^{-2}\bigr\}.
\end{equation}
Thus the guaranteed decay in exponential for $r=0$, stretched-exponential for
$0<r<1$, and polynomial for $r=1$. To compare the trajectories obtained for different values of $r$, we use the
data of \cite[Section~6.2]{AP19}: $t_0=1$, $x_0=(10,10)$, $v_0=(0,0)$,
$\alpha=10$ and $c=(1+\varepsilon)/\alpha^2$ with $\varepsilon=1+2/(\alpha-2)$,
that is, $c=0.0225$. For these values, \eqref{eq:power_parameter} holds for
every $r\in[0,1]$, and for $r=1$ system \eqref{eq:power_HB} is equation (E5)
of \cite[Table~1]{AP19}. We solve \eqref{eq:power_HB} numerically with the
LSODA method (through SciPy's \texttt{odeint}) with relative tolerance
$10^{-12}$. Table~\ref{tab:rotation-distance} reports the distance to the
solution at several times.

\begin{table}[ht]
\centering
\caption{Distance $\|x(t)-x_\infty\|$ to the unique zero $x_\infty=(0,0)$ of
the rotation for the solution of \eqref{eq:power_HB} with $t_0=1$,
$x_0=(10,10)$, $v_0=(0,0)$, $\alpha=10$ and $c=0.0225$.}
\label{tab:rotation-distance}
\begin{tabular}{cccc}
\toprule
$r$ & $t=10$ & $t=10^{2}$ & $t=10^{3}$ \\
\midrule
$0$    & 14.0 & 12.5 & 4.06 \\
$0.25$ & 13.6 & 1.56 & $1.52\times10^{-44}$ \\
$0.5$  & 12.2 & $3.78\times10^{-8}$ & $6.53\times10^{-89}$ \\
$0.75$ & 8.19 & $3.34\times10^{-8}$ & $5.63\times10^{-29}$ \\
$1$    & 4.09 & $3.23\times10^{-4}$ & $1.03\times10^{-8}$ \\
\bottomrule
\end{tabular}
\end{table}

We observe the following:
\begin{itemize}
\item at $t=10$, the smallest distance is attained for $r=1$;
\item at $t=10^2$, the choices $r=0.5$ and $r=0.75$ give distances of order
$10^{-8}$, four orders of magnitude below $r=1$;
\item at $t=10^3$, every $r\in\{0.25,0.5,0.75\}$ gives a distance at least
$20$ orders of magnitude below that of $r=1$, the smallest one being
attained for $r=0.5$; for $r=0$ the trajectory is still far from the
solution.
\end{itemize}
In this experiment, intermediate values of $r$ give substantially
smaller distances at the later observation times than either
$r=0$ or $r=1$. The best choice among the tested values changes
with the observation time: $r=1$ gives the smallest distance
at $t=10$, whereas $r=0.5$ does so at $t=10^3$.
The estimates in \eqref{eq:num-rot-pred} describe the dependence
of the decay bounds on $r$, but do not establish an ordering
of the trajectories.

\section{The subdifferential case}\label{sec:subdifferential}
For a convex subdifferential, subregularity can be expressed through
local growth of the objective function \cite{AG08,ZN15}. We recall the
implication needed below, including its modulus.
\begin{remark}
\label{rmk:growth}
Let $T=\partial f$, where $f:\Ha\to\mathbb R\cup\{+\infty\}$
is proper, convex, and lower semicontinuous, and let
$S=\argmin f\ne\varnothing$.
Fix $\bar x\in S$, let $q>0$, and set $p:=1+1/q>1$. Consider
the local growth condition, for some $(\mu,\rho) \in ]0,+\infty[^2$:
\begin{equation}\label{eq:growth_f}
f(x)-\min_{\Ha} f\ge\mu\,\dist(x,S)^p
\qquad(x\in B(\bar x,\rho)).
\end{equation}
Up to constants, this condition is equivalent to metric $q$-subregularity
of $\partial f$ at $\bar x$ on the same ball; see \cite[Theorem~3.3]{AG08}
for $q=1$ and \cite[Theorem~3.1]{ZN15} for general $q>0$. We only need
one direction. For $v\in\partial f(x)$, the subgradient inequality gives
\begin{equation}
f(x)-\min_{\Ha} f\le\langle v,x-P_Sx\rangle
\le\|v\|\dist(x,S).\notag
\end{equation}
Thus, \eqref{eq:growth_f} implies that $\mu \dist(x,S)^{p-1} \leq \|v\|$, from which we deduce the metric $q$-subregularity of $\partial f$ at $\bar x$
with $\kappa=\mu^{-q}$.
\end{remark}
This growth condition lets us apply Theorem~\ref{thm:power-rates} at
the weak limit of the trajectory. The potential also contributes to
the dissipation, as the following estimates show.

\begin{theorem}
\label{thm:power-subdiff}
Let the assumptions of Proposition~\ref{prop:power-energy} hold with
$T=\partial f$, where $f:\Ha\to\mathbb R\cup\{+\infty\}$ is proper,
convex and lower semicontinuous. Use the proximal map and Moreau
envelope defined in \eqref{eq:prox-moreau-def}. With $\lambda_t=ct^{2r}$
as in \eqref{eq:lambda_t}, set
$$
y(t)=\prox_{\lambda_t f}x(t),\quad
W(t)=\frac12\|\dot x(t)\|^2+f_{\lambda_t}(x(t))-\min_{\Ha} f.
$$
For each initial pair, let $x_\infty\in S$ be the weak limit furnished
by Proposition~\ref{prop:anchored}. Then:
\begin{enumerate}
\item\label{thm:power-subdiff1} For every $r\in[0,1]$,
\begin{equation}\label{eq:subdiff_universal}
W(t)=o\bigl(t^{-(1+r)}\bigr),\qquad
f(y(t))-\min_{\Ha} f=o\bigl(t^{-(1+r)}\bigr),
\end{equation}
and
$$
\|\dot x(t)\|=o\bigl(t^{-(1+r)/2}\bigr),\qquad
\|x(t)-y(t)\|=o\bigl(t^{-(1-r)/2}\bigr).
$$
In particular, \eqref{eq:subdiff_universal} also gives the same estimate
for $f_{\lambda_t}(x(t))-\min_{\Ha} f$.
\item\label{thm:power-subdiff2} Suppose that $0\le r<1$ and that, for some $p>2$, the local
growth condition \eqref{eq:growth_f} holds at $x_\infty$, with
constants $\mu,\rho>0$.
Set
\[
\beta_{r,p}:=\frac{1+r}{p-2}.
\]
Then $x(t)\to x_\infty$ strongly, and
\begin{equation}\label{eq:subdiff_trajectory_rate}
\|x(t)-x_\infty\|+t^r\|\dot x(t)\|
=\mathcal O(t^{-\beta_{r,p}}),
\end{equation}
\[
W(t)=\mathcal O\bigl(t^{-p\beta_{r,p}}\bigr),\qquad
f(y(t))-\min_{\Ha} f=\mathcal O\bigl(t^{-p\beta_{r,p}}\bigr).
\]
Consequently,
$$
\|\dot x(t)\|=\mathcal O\bigl(t^{-p\beta_{r,p}/2}\bigr),\qquad
\|x(t)-y(t)\|
=\mathcal O\bigl(t^{-\beta_{r,p}-(1-r)/2}\bigr).
$$
\end{enumerate}
\end{theorem}
\begin{proof}
Write $f^*=\min_{\Ha}f$. Since $T=\partial f$ is maximally monotone,
Proposition~\ref{prop:power-energy} applies. We use its energies and
the notation $v(t)=t^r\dot x(t)$ from Lemma~\ref{lem:timechange}. Since
$(\partial f)_\lambda=\nabla f_\lambda$,
\begin{equation}\label{eq:subdiff_Bs}
B_tx(t)=t^{2r}\nabla f_{\lambda_t}(x(t)).
\end{equation}
For every $\lambda>0$, the Moreau envelope $f_\lambda$ is convex and
differentiable, satisfies $f_\lambda\ge f^*$, and equals $f^*$ on $S$.
Hence,
\begin{equation}\label{eq:subdiff_convexity}
(\forall z\in S)(\forall u\in\Ha)\qquad
\langle u-z,\nabla f_\lambda(u)\rangle
\ge f_\lambda(u)-f_\lambda(z)=f_\lambda(u)-f^*\ge0.
\end{equation}
Fix $z\in S$. By \eqref{eq:a_power}, we can
choose $\eta\in\,]0,1[$ such that
\begin{equation}\label{eq:eta_subdiff}
(1-\eta)ac(\gamma_--a)>\frac14.
\end{equation}
Splitting the last inner product in \eqref{eq:Eprime_anchored}, we get
\begin{align}
\dot{\mathcal E}_r^z(t)
={}&-t^{-r}\Bigl[(\Gamma_r(t)-a)\|v(t)\|^2
 +\langle v(t),B_tx(t)\rangle
 +(1-\eta)a\langle x(t)-z,B_tx(t)\rangle\Bigr]\nonumber\\
&-\eta at^{-r}\langle x(t)-z,B_tx(t)\rangle
 +\frac a2\dot\Gamma_r(t)\|x(t)-z\|^2.\notag
\end{align}
Since $B_tz=0$, the $c$-cocoercivity of $B_t$ provided by Lemma~\ref{lem:rescaled} yields
\begin{equation}
(1-\eta)a\langle x(t)-z,B_tx(t)\rangle
\ge(1-\eta)ac\|B_tx(t)\|^2.\notag
\end{equation}
On the other hand, \eqref{eq:subdiff_Bs} and
\eqref{eq:subdiff_convexity} imply
\begin{equation}
\begin{aligned}
\eta a\langle x(t)-z,B_tx(t)\rangle
&=\eta at^{2r}\langle x(t)-z,\nabla f_{\lambda_t}(x(t))\rangle\\
&\ge\eta at^{2r}\bigl(f_{\lambda_t}(x(t))-f^*\bigr).
\end{aligned}\notag
\end{equation}
Then, combining these last inequalities with Lemma~\ref{lem:quadform}, we deduce
\begin{align}
\dot{\mathcal E}_r^z(t)
&\le-t^{-r}\Bigl[(\gamma_--a)\|v(t)\|^2
 +\langle v(t),B_tx(t)\rangle+(1-\eta)ac\|B_tx(t)\|^2\Bigr]\nonumber\\
&\qquad-a\eta t^r\bigl(f_{\lambda_t}(x(t))-f^*\bigr)
 +\frac a2\dot\Gamma_r(t)\|x(t)-z\|^2\nonumber\\
&\le-\delta_{a,\eta}t^{-r}\bigl(\|v(t)\|^2+\|B_tx(t)\|^2\bigr)
 -a\eta t^r\bigl(f_{\lambda_t}(x(t))-f^*\bigr)+\frac a2\dot\Gamma_r(t)\|x(t)-z\|^2,\notag
\end{align}
where
\[
\delta_{a,\eta}:=
\frac{\gamma_--a+(1-\eta)ac
-\sqrt{(\gamma_--a-(1-\eta)ac)^2+1}}2>0, 
\]
is well defined in view of \eqref{eq:eta_subdiff}.
By \eqref{eq:Gamma_term_bound}, the last term is bounded by
$a\dot\Gamma_r\mathcal E_r^z/(2m_a)$, and using
$\dot\chi_r=-a\dot\Gamma_r\chi_r/(2m_a)$, we obtain
\begin{align}
\dot{\mathcal F}_r^z(t)
&=\chi_r(t)\left[
 \dot{\mathcal E}_r^z(t)
 -\frac{a}{2m_a}\dot\Gamma_r(t)\mathcal E_r^z(t)\right]\nonumber\\
&\le-\chi_r(t)\Bigl[
 \delta_{a,\eta}t^{-r}\bigl(\|v(t)\|^2+\|B_tx(t)\|^2\bigr)
 +a\eta t^r\bigl(f_{\lambda_t}(x(t))-f^*\bigr)\Bigr].
\label{eq:subdiff_anchored_refined}
\end{align}
For each fixed $t$, the infimum defining $\mathcal F_r(t)$ is attained
at $\widehat p_t=P_S(x(t)+v(t)/\Gamma_r(t))$. Letting $h\downarrow0$ in
\eqref{e:boundderivative} and applying
\eqref{eq:subdiff_anchored_refined} at this fixed $\widehat p_t$ gives
\begin{equation}
\dot{\mathcal F}_r(t)
\le-\chi_r(t)t^{-r}\Bigl[
\delta_{a,\eta}\bigl(\|v(t)\|^2+\|B_tx(t)\|^2\bigr)
+a\eta t^{2r}\bigl(f_{\lambda_t}(x(t))-f^*\bigr)\Bigr].\notag
\end{equation}
Substituting $v(t)=t^r\dot x(t)$ and $B_tx(t)=t^{2r}T_{\lambda_t}x(t)$, we have
\begin{equation}\label{eq:subdiff_refined_diss_t}
\dot{\mathcal F}_r(t)
\le-\chi_r(t)t^r\Bigl[
\delta_{a,\eta}\bigl(\|\dot x(t)\|^2
 +t^{2r}\|T_{\lambda_t}x(t)\|^2\bigr)
 +a\eta\bigl(f_{\lambda_t}(x(t))-f^*\bigr)\Bigr].
\end{equation}
Now we proceed to prove the assertions.

 \ref{thm:power-subdiff1} Note that 
$$
\delta_{a,\eta}\|\dot x(t)\|^2+a\eta\bigl(f_{\lambda_t}(x(t))-f^*\bigr)
\ge\min\{2\delta_{a,\eta},a\eta\}
\Bigl(\frac12\|\dot x(t)\|^2+f_{\lambda_t}(x(t))-f^*\Bigr)
=\min\{2\delta_{a,\eta},a\eta\}\,W(t),
$$
thus, since $\chi_r\ge\chi_*$, we deduce from
\eqref{eq:subdiff_refined_diss_t} that
\begin{equation}\label{eq:subdiff_W_diss}
\dot{\mathcal F}_r(t)\le-\chi_*\min\{2\delta_{a,\eta},a\eta\}\,t^rW(t).
\end{equation}
Integrating \eqref{eq:subdiff_W_diss} and using $\mathcal F_r\ge0$, we obtain
\begin{equation}\label{eq:subdiff_W_integrable}
\chi_*\min\{2\delta_{a,\eta},a\eta\}\int_{t_0}^{\infty}t^rW(t)\,dt\le\mathcal F_r(t_0)<+\infty .
\end{equation}
We have $\nabla_x f_\lambda(x)=T_\lambda x$ \cite[Proposition~12.30]{BC17} and
$\partial_\lambda f_\lambda(x)=-\frac12\|T_\lambda x\|^2$
\cite[Eq.~(32)]{AC18}. 
Hence,
$$
\frac{d}{dt}f_{\lambda_t}(x(t))
=\langle T_{\lambda_t}x(t),\dot x(t)\rangle
-\frac{\dot\lambda_t}2\|T_{\lambda_t}x(t)\|^2.
$$
On the other hand, \eqref{eq:power_HB} gives
$$
\frac{d}{dt}\frac12\|\dot x(t)\|^2=\langle\ddot x(t),\dot x(t)\rangle
=-\alpha t^{-r}\|\dot x(t)\|^2-\langle T_{\lambda_t}x(t),\dot x(t)\rangle .
$$
Adding these two identities and using $\dot\lambda_t=2rc\,t^{2r-1}\ge0$, we get
\begin{equation}\label{eq:subdiff_W_monotone}
\dot W(t)=-\alpha t^{-r}\|\dot x(t)\|^2-rc\,t^{2r-1}\|T_{\lambda_t}x(t)\|^2\le0 ,
\end{equation}
showing that $W$ is nonincreasing.
Let $t\ge2t_0$. By \eqref{eq:subdiff_W_monotone},
$$
\int_{t/2}^{t}\tau^rW(\tau)\,d\tau
\ge W(t)\int_{t/2}^{t}\tau^r\,d\tau
=\frac{1-2^{-(1+r)}}{1+r}\,t^{1+r}W(t).
$$
Hence
$$
0\le t^{1+r}W(t)\le \frac{1+r}{1-2^{-(1+r)}}\int_{t/2}^{t}\tau^rW(\tau)\,d\tau,
$$
and the right-hand side tends to $0$ by \eqref{eq:subdiff_W_integrable}.
Thus $W(t)=o(t^{-(1+r)})$. By \eqref{eq:moreau-identity} at $x(t)$ with
$\lambda=\lambda_t$,
\begin{equation}\label{e:moreau_envelope_dem}
f_{\lambda_t}(x(t))-f^*
=\bigl(f(y(t))-f^*\bigr)+\frac{\|x(t)-y(t)\|^2}{2\lambda_t}.
\end{equation}
Consequently,
\begin{align}
0\le f(y(t))-f^*\le f_{\lambda_t}(x(t))-f^*&\le W(t),\label{eq:desfW1}\\
\|\dot x(t)\|^2&\le2W(t)\label{eq:desfW2},\\
\|x(t)-y(t)\|^2&\le2c\,t^{2r}W(t)\label{eq:desfW3}.
\end{align}
The bound \eqref{eq:desfW1} gives \eqref{eq:subdiff_universal} and the estimate for
$f_{\lambda_t}(x(t))-f^*$. Moreover, \eqref{eq:desfW2} implies
$\|\dot x(t)\|=o(t^{-(1+r)/2})$ and \eqref{eq:desfW3} implies
$\|x(t)-y(t)\|=o\bigl(t^{r-(1+r)/2}\bigr)=o\bigl(t^{-(1-r)/2}\bigr)$.
 
 \ref{thm:power-subdiff2}  
Let $0\le r<1$, $p>2$, and set
$q=1/(p-1)\in\,]0,1[$ and $d(t)=\dist(x(t),S)$.
By Remark~\ref{rmk:growth}, condition~\eqref{eq:growth_f}
implies that $\partial f$ is metrically $q$-subregular
at $x_\infty$, with $\kappa=\mu^{-q}$ and radius $\rho$. Proposition~\ref{lem:power-weak-strong} therefore gives
$x(t)\to x_\infty$ strongly. We can then apply
Theorem~\ref{thm:power-rates}.\ref{thm:power-rates2}. Since
$1-q=(p-2)/(p-1)$,
$$
\theta:=\theta_{r,q}=\frac{q(1+3r)}{2(1-q)}=\frac{1+3r}{2(p-2)},
$$
and \eqref{eq:rate_power_qless1}, together with $d(t)\le\|x(t)-x_\infty\|$,
gives
$$
d(t)=\mathcal O(t^{-\theta}),\qquad t^r\|\dot x(t)\|=\mathcal O(t^{-\theta}).
$$
Since $(p-2)\theta=(1+3r)/2$, we deduce
$$
\lambda_td(t)^{p-2}=c\,t^{2r}d(t)^{p-2}=\mathcal O\bigl(t^{-(1-r)/2}\bigr),
\qquad
t^{2r}\bigl(t^r\|\dot x(t)\|\bigr)^{p-2}=\mathcal O\bigl(t^{-(1-r)/2}\bigr).
$$
We can therefore fix
$t_2\ge2t_0$ such that, for every $t\ge t_2$,
\begin{equation}\label{eq:subdiff_tail}
\|x(t)-x_\infty\|<\rho,\qquad
\lambda_td(t)^{p-2}\le1,\qquad
t^{2r}\bigl(t^r\|\dot x(t)\|\bigr)^{p-2}\le1 .
\end{equation}
Let $t\ge t_2$. 
The proximal map is
nonexpansive and fixes $x_\infty$, so
$\|y(t)-x_\infty\|\le\|x(t)-x_\infty\|<\rho$ by \eqref{eq:subdiff_tail}.
Thus \eqref{eq:growth_f} applies at $y(t)\in\dom\partial f\subset\dom f$.
We use again the decomposition given by \eqref{eq:moreau-identity}, and
consider two cases.
\begin{itemize}
\item If $\|x(t)-y(t)\|<d(t)/2$, then $d(t)\le \|x(t)-y(t)\|+\dist(y(t),S)$ gives
$\dist(y(t),S)>d(t)/2$, and \eqref{eq:growth_f} yields
$$
f_{\lambda_t}(x(t))-f^*\ge f(y(t))-f^*\ge\mu\dist(y(t),S)^p
\ge\mu2^{-p}d(t)^p .
$$
\item If $\|x(t)-y(t)\|\ge d(t)/2$ and $d(t)>0$, then \eqref{e:moreau_envelope_dem} and the second inequality in
\eqref{eq:subdiff_tail} give
$$
f_{\lambda_t}(x(t))-f^*\ge\frac{\|x(t)-y(t)\|^2}{2\lambda_t}
\ge\frac{d(t)^2}{8\lambda_t}
=\frac{d(t)^p}{8\lambda_td(t)^{p-2}}\ge\frac{d(t)^p}{8}.
$$
\end{itemize}
Noticing that the case $d(t)=0$ is direct, we conclude
\begin{equation}\label{eq:subdiff_envelope_growth}
f_{\lambda_t}(x(t))-f^*\ge C_p\,d(t)^p,
\qquad C_p:=\min\{2^{-p}\mu,1/8\},\qquad t\ge t_2 .
\end{equation}
It follows from the last inequality in 
\eqref{eq:subdiff_tail} that 
$$
\|\dot x(t)\|^2=t^{-2r}(t^r\|\dot x(t)\|)^2\ge (t^r\|\dot x(t)\|)^{p-2}(t^r\|\dot x(t)\|)^2=(t^r\|\dot x(t)\|)^p,\qquad t\ge t_2 .
$$
Hence, since $\chi_r\ge\chi_*$, \eqref{eq:subdiff_refined_diss_t} and \eqref{eq:subdiff_envelope_growth}  yield,
$$
\dot{\mathcal F}_r(t)
\le-\chi_*t^r\bigl[\delta_{a,\eta}\|\dot x(t)\|^2+a\eta C_p\,d(t)^p\bigr]
\le-\chi_*\min\{\delta_{a,\eta},a\eta C_p\}t^r\bigl((t^r\|\dot x(t)\|)^p+d(t)^p\bigr).
$$
By convexity
$(t^r\|\dot x(t)\|)^p+d(t)^p\ge2^{1-p/2}((t^r\|\dot x(t)\|)^2+d(t)^2)^{p/2}$ and from
\eqref{eq:energy-t} 
$(t^r\|\dot x(t)\|)^2+d(t)^2=t^{2r}\|\dot x(t)\|^2+d(t)^2\ge\mathcal F_r(t)/M_a$.
Therefore, for $t \geq t_2$,
\begin{equation}\label{eq:subdiff_bernoulli}
\dot{\mathcal F}_r(t)\le-K_1t^r\mathcal F_r(t)^{p/2},  \quad \textnormal{ where }\quad K_1:=2^{1-p/2}M_a^{-p/2}\chi_*\min\{\delta_{a,\eta},a\eta C_p\},
\end{equation}
Hence, $\mathcal F_r$ is nonnegative and nonincreasing. If
$\mathcal F_r(\bar t)=0$ for some $\bar t$, then $\mathcal F_r\equiv0$ on
$[\bar t,+\infty[$ and there is nothing to prove. Otherwise
by
\eqref{eq:subdiff_bernoulli},
$$
\frac{d}{dt} (\mathcal F_r^{1-p/2} (t))=\Bigl(1-\frac p2\Bigr)\mathcal F_r(t)^{-p/2}\dot{\mathcal F}_r(t)
\ge\frac{p-2}2K_1\,t^r .
$$
Integrating on $[t_2,t]$, for $t\ge2^{1/(1+r)}t_2$, we conclude 
$$
\mathcal F_r^{1-p/2} (t)\geq \mathcal F_r^{1-p/2} (t) - \mathcal F_r^{1-p/2} (t_2)\ge\frac{(p-2)K_1}{2(1+r)}\bigl(t^{1+r}-t_2^{1+r}\bigr)
\ge\frac{(p-2)K_1}{4(1+r)}\,t^{1+r}.
$$
Since $1-p/2<0$, this is equivalent to
\begin{equation}\label{eq:subdiff_F_rate}
\mathcal F_r(t)\le\left(\frac{4(1+r)}{(p-2)K_1}\right)^{\frac2{p-2}}
t^{-\frac{2(1+r)}{p-2}}
=\mathcal O\bigl(t^{-2\beta_{r,p}}\bigr).
\end{equation}
Combining the lower bound in \eqref{eq:energy-t} with \eqref{eq:subdiff_F_rate}, we obtain
\[
t^{2r}\|\dot x(t)\|^2 + d(t)^2 \le \frac{\mathcal F_r(t)}{m_a\chi_*} = \mathcal O\bigl(t^{-2\beta_{r,p}}\bigr).
\]
This yields $t^r\|\dot x(t)\| = \mathcal O\bigl(t^{-\beta_{r,p}}\bigr)$, while $\|x(t)-x_\infty\| = \mathcal O\bigl(t^{-\beta_{r,p}}\bigr)$ follows from \eqref{eq:strong_rate_power}. This proves \eqref{eq:subdiff_trajectory_rate}.
Set $K:=\chi_*\min\{2\delta_{a,\eta},a\eta\}>0$.
For $t\ge2^{1+1/(1+r)}t_2$, integrating \eqref{eq:subdiff_W_diss} on
$[t/2,t]$ and using the monotonicity of $W$, we obtain
$$
\frac{1-2^{-(1+r)}}{1+r}\,t^{1+r}W(t)
\le\int_{t/2}^{t}\tau^rW(\tau)\,d\tau
\le\frac{\mathcal F_r(t/2)-\mathcal F_r(t)}K
\le\frac{\mathcal F_r(t/2)}K .
$$
By \eqref{eq:subdiff_F_rate} at $t/2$, we get
$W(t)=\mathcal O\bigl(t^{-(1+r)-2\beta_{r,p}}\bigr)$. Since
$$
(1+r)+2\beta_{r,p}=(1+r)\Bigl(1+\frac2{p-2}\Bigr)=\frac{p(1+r)}{p-2}=p\beta_{r,p},
$$
we have $W(t)=\mathcal O(t^{-p\beta_{r,p}})$. Hence \eqref{eq:desfW1}-\eqref{eq:desfW2} yield
$$
f(y(t))-f^*\le W(t)=\mathcal O\bigl(t^{-p\beta_{r,p}}\bigr),\qquad
\|\dot x(t)\|\le\sqrt{2W(t)}=\mathcal O\bigl(t^{-p\beta_{r,p}/2}\bigr),
$$
$$
\|x(t)-y(t)\|\le\sqrt{2c\,t^{2r}W(t)}=\mathcal O\bigl(t^{r-p\beta_{r,p}/2}\bigr)
=\mathcal O\bigl(t^{-\beta_{r,p}-(1-r)/2}\bigr).
$$
\end{proof}
\begin{remark} \begin{enumerate}
    \item The rates in Theorem~\ref{thm:power-subdiff}.\ref{thm:power-subdiff1}
coincide with those of
\cite[Theorem~5.6]{AC18} for
 $\gamma(t)=\alpha t^{-r}$ and $\lambda_t=ct^{2r}$ in the common parameter range.
 Theorem~\ref{thm:power-subdiff}.\ref{thm:power-subdiff2} additionally
assumes local growth of order $p>2$ and yields faster value decay
and a norm rate for $x(t)-x_\infty$ when $r<1$.
\item For descent sequences satisfying conditions \textup{(H1)}--\textup{(H2)}
of \cite{BNPS17} and remaining in the neighborhood where
\eqref{eq:growth_f} holds, the polynomial growth assumption gives
a desingularizing function of the form $\varphi(u)=Cu^{1/p}$.
Specializing \cite[Theorem~16 and Corollary~19]{BNPS17}
to this function yields convergence to some $x^*\in S$ and,
for $p>2$,
\[
f(x_k)-\min_{\Ha}f=\mathcal O(k^{-p/(p-2)}),
\qquad
\|x_k-x^*\|=\mathcal O(k^{-1/(p-2)}).
\]
Theorem~\ref{thm:power-subdiff} gives, for $0\le r<1$,
$$
\|x(t)-x_\infty\|=\mathcal O\bigl(t^{-(1+r)/(p-2)}\bigr),
\qquad
f_{ct^{2r}}(x(t))-\min_{\Ha} f
=\mathcal O\bigl(t^{-p(1+r)/(p-2)}\bigr).
$$
At $r=0$ the distance exponent agrees with the displayed
first-order exponent; for $0<r<1$ the continuous-time exponent is larger.
These are exponents of estimates in different time scales; they do not
by themselves compare computational cost or establish matching lower
bounds. At $r=1$ the exponent additionally depends on $a,c,\alpha$
and the local regularity modulus through \eqref{eq:theta_endpoint_power}.
Related polynomial exponents for unregularized smooth inertial
gradient systems, under additional geometric assumptions, appear in
\cite{SDR20}; our estimate concerns the Yosida-regularized system
with possibly nonsmooth $f$. Neither the comparison of exponents
nor the analysis here establishes an optimal computational complexity.
\end{enumerate}
\end{remark}
We illustrate the improved rates with a convex power function. On $\Ha=\R^2$, let
$f(x)=\frac1p\|x\|^p$ with $p>2$. Then $S=\argmin f=\{0\}$,
$\min_{\Ha}f=0$ and $f(x)-\min_{\Ha}f=\frac1p\dist(x,S)^p$, so the growth
condition \eqref{eq:growth_f} holds at $x_\infty=0$ with $\mu=1/p$ and any
radius $\rho>0$. Hence, for $0\le r<1$,
Theorem~\ref{thm:power-subdiff}.\ref{thm:power-subdiff2} gives
\begin{equation}\label{eq:num-pnorm-pred}
\|x(t)-x_\infty\|=\mathcal O\bigl(t^{-\beta_{r,p}}\bigr),\qquad
W(t)=\mathcal O\bigl(t^{-p\beta_{r,p}}\bigr),\qquad
\beta_{r,p}=\frac{1+r}{p-2}.
\end{equation}
Since $\partial f$ is metrically $q$-subregular with $q=1/(p-1)$,
Theorem~\ref{thm:power-rates}.\ref{thm:power-rates2} also applies, but it
only gives the smaller exponent $\theta_{r,q}=\frac{1+3r}{2(p-2)}$; the
gain comes from the potential structure exploited in
Theorem~\ref{thm:power-subdiff}. The case $r=1$ is not covered by
\eqref{eq:num-pnorm-pred}; in that case,
Theorem~\ref{thm:power-subdiff}.\ref{thm:power-subdiff1} gives
$W(t)=o(t^{-2})$, and
Theorem~\ref{thm:power-rates}.\ref{thm:power-rates3} gives a polynomial
rate for $\|x(t)-x_\infty\|$. The proximal map of $f$ is radial,
$\prox_{\lambda f}(x)=(1-\delta)x$, where $\delta\in[0,1[$ solves the scalar
equation $\delta=\lambda\|x\|^{p-2}(1-\delta)^{p-1}$, which we solve by
Newton's method. We take $p\in\{3,4,6\}$, $x_0=(1,1)$ and $v_0=(0,0)$; the
remaining data are those used for the rotation example in Section~\ref{sec:power-damping}.
Table~\ref{tab:pnorm-distance} reports the distance to the solution.
\begin{table}[ht]
\centering
\caption{Distance $\|x(t)-x_\infty\|$ to the unique minimizer
$x_\infty=(0,0)$ of $f=\frac1p\|\cdot\|^p$ for the solution of
\eqref{eq:power_HB} with $T=\partial f$, $t_0=1$, $x_0=(1,1)$,
$v_0=(0,0)$, $\alpha=10$ and $c=0.0225$.}
\label{tab:pnorm-distance}
\begin{tabular}{cccccc}
\toprule
$p$ & $r$ & $t=10$ & $t=10^{2}$ & $t=10^{3}$ & $t=10^{4}$ \\
\midrule
\multirow{5}{*}{$3$} & $0$ & 0.634 & 0.0950 & $9.95\times10^{-3}$ & $1.00\times10^{-3}$ \\
 & $0.25$ & 0.506 & 0.0393 & $2.23\times10^{-3}$ & $1.25\times10^{-4}$ \\
 & $0.5$ & 0.394 & 0.0157 & $4.84\times10^{-4}$ & $1.51\times10^{-5}$ \\
 & $0.75$ & 0.304 & $6.54\times10^{-3}$ & $1.09\times10^{-4}$ & $1.86\times10^{-6}$ \\
 & $1$ & 0.240 & $2.98\times10^{-3}$ & $2.98\times10^{-5}$ & $2.98\times10^{-7}$ \\
\midrule
\multirow{5}{*}{$4$} & $0$ & 0.670 & 0.223 & 0.0707 & 0.0224 \\
 & $0.25$ & 0.576 & 0.141 & 0.0334 & $7.91\times10^{-3}$ \\
 & $0.5$ & 0.492 & 0.0885 & 0.0155 & $2.75\times10^{-3}$ \\
 & $0.75$ & 0.421 & 0.0564 & $7.31\times10^{-3}$ & $9.57\times10^{-4}$ \\
 & $1$ & 0.365 & 0.0381 & $3.81\times10^{-3}$ & $3.81\times10^{-4}$ \\
\midrule
\multirow{5}{*}{$6$} & $0$ & 0.724 & 0.399 & 0.224 & 0.126 \\
 & $0.25$ & 0.662 & 0.317 & 0.154 & 0.0748 \\
 & $0.5$ & 0.605 & 0.250 & 0.105 & 0.0441 \\
 & $0.75$ & 0.556 & 0.199 & 0.0717 & 0.0260 \\
 & $1$ & 0.514 & 0.163 & 0.0515 & 0.0163 \\
\bottomrule
\end{tabular}
\end{table}
We observe that, for every $p$ and every reported time, the distance
decreases as $r$ increases. For instance, for $p=3$ and $t=10^4$, it goes
from $1.0\times10^{-3}$ for $r=0$ to $1.9\times10^{-6}$ for $r=0.75$ and
$3.0\times10^{-7}$ for $r=1$. For $0\le r<1$, the decrease observed in the table is consistent
with the increase of $\beta_{r,p}$ in \eqref{eq:num-pnorm-pred}.
The entries for $r=1$ lie outside the range of that estimate.
\FloatBarrier
\section{Conclusion}\label{sec:conclusions}
In this paper, we studied a family of inertial dynamics governed by the
Yosida approximation of a maximally monotone operator, with damping
coefficient given by a power of time and regularization parameter
proportional to the inverse square of the damping. Using energies
anchored at each zero of the operator, we proved weak convergence of the
trajectories under an explicit condition on the parameters. Then we
showed that metric subregularity at the weak limit yields strong
convergence and rates for the distance to the limit, the velocity, the
acceleration and the Yosida residual. These rates are exponential,
stretched exponential or polynomial, according to the order of
subregularity and the damping exponent. The subregularity assumption is
used only at the point selected by the trajectory, without smallness of
the initial data and without uniqueness of the zero. We also obtained
the corresponding results for the first-order Yosida flow.

In the subdifferential case, we recovered the known estimates for the
objective values. Under local growth of the objective, we obtained
faster rates for the trajectory and for the objective gap at the
proximal point than those given by subregularity alone. Our numerical
experiments with a planar rotation, which satisfies our assumption but
not the growth condition of \cite{AP19}, and with power functions,
illustrate these results and show the influence of the damping exponent
on the decay of the trajectories.

Natural extensions of this work include matching lower bounds for the
obtained exponents, the faster rate for convex potentials when the
damping is inversely proportional to time, and the design of inertial
proximal algorithms with varying regularization that preserve these
norm estimates \cite{AA-2001,AC20,ATC}.

\section*{Acknowledgments}
The first author was partially supported by Centro de Modelamiento Matemático (CMM) BASAL Fund FB210005 for Centers of Excellence, and FONDECYT Iniciación Grant 11261620. The second author was partially supported by ANID through FONDECYT Iniciación Grant 11250164.


\begin{thebibliography}{99}

\bibitem{A00}
F.~Alvarez.
\newblock On the minimizing property of a second order dissipative system in Hilbert spaces.
\newblock SIAM J. Control Optim. \textbf{38}, 1102--1119 (2000).
\newblock \url{https://doi.org/10.1137/S0363012998335802}.

\bibitem{AA-2001}
F.~Alvarez and H.~Attouch.
\newblock An inertial proximal method for maximal monotone operators via discretization of a nonlinear oscillator with damping.
\newblock Set-Valued Anal. \textbf{9}, 3--11 (2001).
\newblock \url{https://doi.org/10.1023/A:1011253113155}.

\bibitem{AAS-16}
M.~M. Alves, H.~Attouch, and B.~F. Svaiter.
\newblock A dynamic approach to a proximal-Newton method for monotone inclusions in Hilbert spaces, with complexity $\mathcal O(1/n^2)$.
\newblock J. Convex Anal. \textbf{23}, 139--180 (2016).
\newblock \url{https://doi.org/10.68381/jca23006}.

\bibitem{AG08}
F.~J. Arag\'on Artacho and M.~H. Geoffroy.
\newblock Characterization of metric regularity of subdifferentials.
\newblock J. Convex Anal. \textbf{15}, 365--380 (2008).
\newblock \url{https://doi.org/10.68381/jca15026}.

\bibitem{ABHN26}
H.~Attouch, R.~I. Bo\c{t}, D.~A. Hulett, and D.-K. Nguyen.
\newblock Recovering Nesterov accelerated dynamics from heavy ball dynamics via time rescaling.
\newblock SIAM J. Control Optim. \textbf{64}, 1040--1067 (2026).
\newblock \url{https://doi.org/10.1137/25M1757903}.

\bibitem{AC17}
H.~Attouch and A.~Cabot.
\newblock Asymptotic stabilization of inertial gradient dynamics with time-dependent viscosity.
\newblock J. Differential Equations \textbf{263}, 5412--5458 (2017).
\newblock \url{https://doi.org/10.1016/j.jde.2017.06.024}.

\bibitem{AC18}
H.~Attouch and A.~Cabot.
\newblock Convergence of damped inertial dynamics governed by regularized maximally monotone operators.
\newblock J. Differential Equations \textbf{264}, 7138--7182 (2018).
\newblock \url{https://doi.org/10.1016/j.jde.2018.02.017}.

\bibitem{AC20}
H.~Attouch and A.~Cabot.
\newblock Convergence of a relaxed inertial proximal algorithm for maximally monotone operators.
\newblock Math. Program. \textbf{184}, 243--287 (2020).
\newblock \url{https://doi.org/10.1007/s10107-019-01412-0}.

\bibitem{ATC}
H.~Attouch and A.~Cabot.
\newblock Convergence rate of a relaxed inertial proximal algorithm for convex minimization.
\newblock Optimization \textbf{69}, 1281--1312 (2020).
\newblock \url{https://doi.org/10.1080/02331934.2019.1696337}.

\bibitem{ACR19}
H.~Attouch, Z.~Chbani, and H.~Riahi.
\newblock Fast proximal methods via time scaling of damped inertial dynamics.
\newblock SIAM J. Optim. \textbf{29}, 2227--2256 (2019).
\newblock \url{https://doi.org/10.1137/18M1230207}.

\bibitem{AL20}
H.~Attouch and S.~C. L\'aszl\'o.
\newblock Newton-like inertial dynamics and proximal algorithms governed by maximally monotone operators.
\newblock SIAM J. Optim. \textbf{30}, 3252--3283 (2020).
\newblock \url{https://doi.org/10.1137/20M1333316}.

\bibitem{AM11}
H.~Attouch and P.-E. Maing\'e.
\newblock Asymptotic behavior of second-order dissipative evolution equations combining potential with non-potential effects.
\newblock ESAIM Control Optim. Calc. Var. \textbf{17}, 836--857 (2011).
\newblock \url{https://doi.org/10.1051/cocv/2010024}.

\bibitem{AP19}
H.~Attouch and J.~Peypouquet.
\newblock Convergence of inertial dynamics and proximal algorithms governed by maximally monotone operators.
\newblock Math. Program. \textbf{174}, 391--432 (2019).
\newblock \url{https://doi.org/10.1007/s10107-018-1252-x}.

\bibitem{AzeCorvellec04}
D.~Az\'e and J.-N. Corvellec.
\newblock Characterizations of error bounds for lower semicontinuous functions on metric spaces.
\newblock ESAIM Control Optim. Calc. Var. \textbf{10}, 409--425 (2004).
\newblock \url{https://doi.org/10.1051/cocv:2004013}.

\bibitem{BC17}
H.~H. Bauschke and P.~L. Combettes.
\newblock \emph{Convex Analysis and Monotone Operator Theory in Hilbert Spaces}, 2nd ed.
\newblock Springer, Cham (2017).
\newblock \url{https://doi.org/10.1007/978-3-319-48311-5}.

\bibitem{Bru75}
R.~E. Bruck.
\newblock Asymptotic convergence of nonlinear contraction semigroups in Hilbert space.
\newblock J. Funct. Anal. \textbf{18}, 15--26 (1975).

\bibitem{BDLM10}
J.~Bolte, A.~Daniilidis, O.~Ley, and L.~Mazet.
\newblock Characterizations of {\L}ojasiewicz inequalities: subgradient flows, talweg, convexity.
\newblock Trans. Amer. Math. Soc. \textbf{362}, 3319--3363 (2010).
\newblock \url{https://doi.org/10.1090/S0002-9947-09-05048-X}.

\bibitem{BNPS17}
J.~Bolte, T.~P. Nguyen, J.~Peypouquet, and B.~W. Suter.
\newblock From error bounds to the complexity of first-order descent methods for convex functions.
\newblock Math. Program. \textbf{165}, 471--507 (2017).
\newblock \url{https://doi.org/10.1007/s10107-016-1091-6}.


\bibitem{CET21}
E.~R. Csetnek, A.~Eberhard, and M.~K. Tam.
\newblock Convergence rates for boundedly regular systems.
\newblock Adv. Comput. Math. \textbf{47}, 62 (2021).
\newblock \url{https://doi.org/10.1007/s10444-021-09891-6}.

\bibitem{CY14}
E.~Corman and X.~Yuan.
\newblock A generalized proximal point algorithm and its convergence rate.
\newblock SIAM J. Optim. \textbf{24}, 1614--1638 (2014).
\newblock \url{https://doi.org/10.1137/130940402}.

\bibitem{DL18}
D.~Drusvyatskiy and A.~S. Lewis.
\newblock Error bounds, quadratic growth, and linear convergence of proximal methods.
\newblock Math. Oper. Res. \textbf{43}, 919--948 (2018).
\newblock \url{https://doi.org/10.1287/moor.2017.0889}.

\bibitem{LM12}
G.~Li and B.~S. Mordukhovich.
\newblock H\"older metric subregularity with applications to proximal point method.
\newblock SIAM J. Optim. \textbf{22}, 1655--1684 (2012).
\newblock \url{https://doi.org/10.1137/120864660}.

\bibitem{RT25}
D.~R. Luke and M.~K. Tam.
\newblock Generalized monotonicity and the proximal point algorithm.
\newblock Math. Oper. Res., published online (2025).
\newblock \url{https://doi.org/10.1287/moor.2025.0863}.

\bibitem{MO15}
B.~S. Mordukhovich and W.~Ouyang.
\newblock Higher-order metric subregularity and its applications.
\newblock J. Global Optim. \textbf{63}, 777--795 (2015).
\newblock \url{https://doi.org/10.1007/s10898-015-0271-x}.

\bibitem{Op67}
Z.~Opial.
\newblock Weak convergence of the sequence of successive approximations for nonexpansive mappings.
\newblock Bull. Amer. Math. Soc. \textbf{73}, 591--597 (1967).
\newblock \url{https://doi.org/10.1090/S0002-9904-1967-11761-0}.

\bibitem{Roc70}
R.~T. Rockafellar.
\newblock \emph{Convex Analysis}.
\newblock Princeton University Press, Princeton (1970).
\newblock \url{https://doi.org/10.1515/9781400873173}.

\bibitem{Roc70b}
R.~T. Rockafellar.
\newblock On the maximal monotonicity of subdifferential mappings.
\newblock Pacific J. Math. \textbf{33}, 209--216 (1970).
\newblock \url{https://doi.org/10.2140/pjm.1970.33.209}.

\bibitem{Roc76}
R.~T. Rockafellar.
\newblock Monotone operators and the proximal point algorithm.
\newblock SIAM J. Control Optim. \textbf{14}, 877--898 (1976).
\newblock \url{https://doi.org/10.1137/0314056}.

\bibitem{Roc23}
R.~T. Rockafellar.
\newblock Generic linear convergence through metric subregularity in a variable-metric extension of the proximal point algorithm.
\newblock Comput. Optim. Appl. \textbf{86}, 1327--1346 (2023).
\newblock \url{https://doi.org/10.1007/s10589-023-00494-z}.

\bibitem{RW98}
R.~T. Rockafellar and R.~J.-B. Wets.
\newblock \emph{Variational Analysis}.
\newblock Springer, Berlin (1998).
\newblock \url{https://doi.org/10.1007/978-3-642-02431-3}.

\bibitem{SDR20}
O.~Sebbouh, C.~Dossal, and A.~Rondepierre.
\newblock Convergence rates of damped inertial dynamics under geometric conditions and perturbations.
\newblock SIAM J. Optim. \textbf{30}, 1850--1877 (2020).
\newblock \url{https://doi.org/10.1137/19M1272767}.

\bibitem{TY18}
M.~Tao and X.~Yuan.
\newblock On the optimal linear convergence rate of a generalized proximal point algorithm.
\newblock J. Sci. Comput. \textbf{74}, 826--850 (2018).
\newblock \url{https://doi.org/10.1007/s10915-017-0477-9}.

\bibitem{wang2023}
J.~Wang, C.~Li, and K.~F. Ng.
\newblock Convergence rate of inexact proximal point algorithms for operator with H\"older metric subregularity.
\newblock SIAM J. Optim. \textbf{33}, 1996--2020 (2023).
\newblock \url{https://doi.org/10.1137/22M152147X}.

\bibitem{ZN15}
X.~Y. Zheng and K.-F. Ng.
\newblock H\"older weak sharp minimizers and H\"older tilt-stability.
\newblock Nonlinear Anal. \textbf{120}, 186--201 (2015).
\newblock \url{https://doi.org/10.1016/j.na.2015.02.020}.

\end{thebibliography}
\end{document}